\documentclass[11pt,reqno]{amsart}
\usepackage[T1]{fontenc}
\usepackage{lmodern}
\usepackage[margin=1in,headheight=14pt]{geometry}
\usepackage{amsmath,amssymb,mathtools,mathrsfs}
\usepackage{enumitem}
\usepackage[expansion=false]{microtype}
\usepackage{needspace}
\usepackage{hyperref}

\numberwithin{equation}{section}
\newtheorem{theorem}{Theorem}[section]
\newtheorem{proposition}[theorem]{Proposition}
\newtheorem{lemma}[theorem]{Lemma}
\newtheorem{corollary}[theorem]{Corollary}
\theoremstyle{definition}
\newtheorem{example}[theorem]{Example}
\setlist[enumerate,1]{label=\textup{(\roman*)},leftmargin=2.5em,itemsep=3pt,topsep=5pt}
\allowdisplaybreaks[2]
\title[Hausdorff Chow groups and Abel--Jacobi kernels]{Hausdorff Chow groups, adequate equivalence, and Abel--Jacobi kernels}

\author[Y. Chen]{Youming Chen}
\address{School of Mathematical Science, Chongqing University of Technology,
Chongqing 400054, P. R. China}
\email{youmingchen@cqut.edu.cn}

\author[W. Hu]{Wenchuan Hu}
\address{School of Mathematics, Sichuan University, Chengdu 610064, P. R. China}
\email{huwenchuan@gmail.com}
\email{wenchuan@scu.edu.cn}

\date{}
\begin{document}
\raggedbottom

\begin{abstract}
For a reduced connected complex projective variety, 
we prove that the kernel of the map from the Chow group to its Hausdorff quotient is divisible. 
In particular, every torsion class in the quotient admits a lift of the same order. 
Any surjective morphism of varieties induces a surjective open map on the identity components of these quotients. 
For smooth projective varieties, we prove the joint continuity of the intersection pairing, 
and show that the closure of rational equivalence is an adequate equivalence relation. 
The algebraically trivial classes in the Hausdorff Chow ring form a square-zero ideal. 
We further obtain an action of birational correspondences on quotients of Abel–Jacobi kernels. 
For a family of normal rational fourfolds, 
we identify the torsion subgroup of the Hausdorff group of one-cycles 
with the integral Hodge defect of a hypersurface threefold, 
and compute the rational dimension of the kernel of the quotient map.
\end{abstract}
\maketitle

\section{Introduction}
When a sequence of rationally trivial cycles converges in the Chow topology,
its limit can have nonzero Chow class. The Hausdorff quotient of the Chow group
identifies such a class with zero. This raises two questions.
Does the intersection product descend continuously to this quotient?
Which geometric information survives the passage to the quotient?

Lima-Filho proposed that the more complicated homotopy of a cycle space
should be concentrated in the closure of rational equivalence \cite[Section~3.5.3]{LF04}.
The second author in \cite[Theorem~1.1]{HuClosures} identified the homotopy groups of this
closure in degrees at least two with Lawson homology, 
introduced by Friedlander \cite[Definition~2.3]{Friedlander91},
and described the quotient of algebraically trivial cycles by this closure 
as a weak product of circles and compared it with the Walker Jacobian.
We use these results to pass from the topology of individual cycle groups
to intersection products and actions of correspondences.

We work over $\mathbb{C}$. Unless otherwise specified, varieties are reduced
and connected. We identify a complex abelian variety with its group of
complex points, endowed with the analytic topology when a topology is required.
Let $X$ be a projective variety of dimension $n$.
Let $\mathcal{Z}_p(X)$ denote the group of algebraic $p$-cycles with the Chow topology \cite[p.~266, (2.6)]{Lawson89},
and write
\[
 G_p(X)=\mathcal{Z}_p(X)_{\mathrm{alg}},\quad
 R_p(X)=\mathcal{Z}_p(X)_{\mathrm{rat}},\quad
 \operatorname{CR}_p(X)=\overline{R_p(X)}.
\]
The subscripts denote algebraic and rational equivalence to zero.
Define
\[
 \begin{aligned}
 \operatorname{CH}_p(X)&=\mathcal{Z}_p(X)/R_p(X),&
 A_p(X)&=G_p(X)/R_p(X),\\
 D_p(X)&=\operatorname{CR}_p(X)/R_p(X),&
 Q_p(X)&=G_p(X)/\operatorname{CR}_p(X),
 \end{aligned}
 \quad
 \operatorname{CH}^{\mathrm{Haus}}_p(X)=\mathcal{Z}_p(X)/\operatorname{CR}_p(X).
\]
Quotients of cycle spaces carry the quotient topology. Thus
$\operatorname{CH}_p(X)_{\mathrm{Chow}}$ denotes the ordinary Chow group with this topology.
We regard $A_p(X)$ and $D_p(X)$ as abstract groups unless otherwise specified.
For smooth $X$, superscripts index codimension, so that $D^r(X)=D_{n-r}(X)$,
and a superscript $*$ denotes the direct sum over all codimensions.
We write $\operatorname{CH}^{\mathrm{Haus}}_p(X)$ in dimension $p$
and $\operatorname{CH}^r_{\mathrm{Haus}}(X)$ in codimension $r$.
For an abelian group $B$, set $B_{\mathbb{Q}}=B\otimes_{\mathbb{Z}}\mathbb{Q}$,
$B_{\mathrm{tors}}=\{b\in B:Nb=0\text{ for some }N\geq1\}$ and
$B_{\mathrm{free}}=B/B_{\mathrm{tors}}$. We write $B_{\mathrm{disc}}$ for
the discrete group and $\mathfrak{c}=|\mathbb{C}|$ for the cardinality of the continuum.
On singular varieties, all Chow groups are ordinary dimension indexed
groups, including cycles supported in the singular locus.

We first consider torsion in the Hausdorff quotient. Write $B[N]$ for
the subgroup killed by $N$ in an abelian group $B$.

\begin{theorem}
Let $X$ be a connected reduced projective variety and $0\leq p\leq\dim X$.
The group $D_p(X)$ is divisible. 
For every $N\geq1$, the sequence
\[
 0\longrightarrow D_p(X)[N]\longrightarrow A_p(X)[N]\longrightarrow
 \Lambda_p(X)/N\Lambda_p(X)\longrightarrow0
\]
is exact, where $\Lambda_p(X)=\pi_1(Q_p(X),0)$. Moreover,
\[
 \overline{\{z\in\mathcal{Z}_p(X):Nz\in R_p(X)\}}
 =\{z\in\mathcal{Z}_p(X):Nz\in\operatorname{CR}_p(X)\}.
\]
\end{theorem}

Theorem~\ref{thm:divisibility} and \eqref{eq:torusN} give lifts of
prescribed order, refining the primary torsion lifting of
\cite[Lemma~8.8]{HuClosures}. The resulting splitting of the topological
Chow group is given in Proposition~\ref{prop:chowtopology}.
We next turn to intersection theory.

\begin{theorem}
Let $X$ be smooth, connected, and projective.
The Chow product is jointly continuous for the Chow quotient topologies.
The relation
\[
 z\equiv_{\operatorname{CR}}z'
 \quad\Longleftrightarrow\quad z-z'\in\operatorname{CR}_p(X)
\]
is an adequate equivalence.
The subgroup $D^*(X)$ is an ideal in $\operatorname{CH}^*(X)$,
and $\operatorname{CH}^*_{\mathrm{Haus}}(X)$ is a commutative graded topological ring satisfying
\[
 Q^i(X)Q^j(X)=0.
\]
The kernel of the quotient functor from correspondences modulo closure equivalence to correspondences modulo algebraic equivalence is a square-zero ideal.
\end{theorem}

The Friedlander–Lawson moving lemma 
\cite[Theorem~3.1 and Corollary~3.3]{FL98} supplies the moves in
Section~\ref{sec:intersection}. 
Passing to Chow classes makes the products
for different degree bounds agree. The square-zero assertion then follows
from divisibility and density of torsion in the quotient tori.
For comparison, Voevodsky's nilpotence theorem
\cite[Corollary~3.3]{Voevodsky} concerns powers of individual algebraically
trivial self-correspondences under composition modulo rational equivalence
with rational coefficients. Here the coarser closure
equivalence gives a uniform vanishing statement for the composite of any two
algebraically trivial correspondences.

The quotient lattice $\Lambda_p(X)$ is free abelian of finite or countable
rank $s_p(X)$ \cite[Theorem~1.1 and Section~8.1]{HuClosures}.
We retain the order of the entries in
$\boldsymbol{\Lambda}(X)=(\Lambda_0(X),\ldots,\Lambda_n(X))$
and write $\boldsymbol{s}(X)=(s_0(X),\ldots,s_n(X))$.
For smooth $X$, set $\Lambda^r(X)=\Lambda_{n-r}(X)$.

\begin{theorem}
Let $X$ and $Y$ be smooth connected projective varieties.
\begin{enumerate}
\item The actions of algebraic correspondences on $Q^r$
and $\Lambda^r$ depend only on their algebraic equivalence classes.
In particular, the identity component $\operatorname{Aut}^0(X)$ acts trivially.
\item
If $f:Y\longrightarrow X$ is surjective,
there are a positive integer $d$ and,
for every $0\leq p<\dim X$,
homomorphisms
\[
 \tau_{f,p}:\Lambda_p(X)\longrightarrow\Lambda_p(Y),\quad
 f_{\Lambda,p}\tau_{f,p}=d\operatorname{id}_{\Lambda_p(X)},
\]
where $f_{\Lambda,p}$ is induced by proper pushforward.
Thus, the rationalized pushforward is split surjective.
An isogeny of complex abelian varieties
induces rational lattice isomorphisms in every cycle dimension.
\item
Let $\mathcal{V}$ be a vector bundle of rank $e\geq1$ on $X$,
and let $Z\subset X$ be smooth connected of codimension $c\geq2$.
For $\mathcal{B}^r=D^r,Q^r,\operatorname{CH}^r_{\mathrm{Haus}}$, or $\Lambda^r$,
the standard geometric correspondences induce
\[
 \begin{aligned}
 \mathcal{B}^r(\mathbb{P}_X(\mathcal{V}))
 &\cong\bigoplus_{a=0}^{e-1}\mathcal{B}^{r-a}(X),\\
 \mathcal{B}^r(\operatorname{Bl}_ZX)
 &\cong\mathcal{B}^r(X)\oplus\bigoplus_{a=1}^{c-1}\mathcal{B}^{r-a}(Z).
 \end{aligned}
\]
The isomorphisms for $Q^r$ and $\operatorname{CH}^r_{\mathrm{Haus}}$ are topological.
The group $D^2(X)$ is a stable birational invariant.
\end{enumerate}
\end{theorem}

We prove the correspondence and transfer assertions in
Subsection~\ref{sec:lattice} and the geometric decompositions in
Section~\ref{sec:geometric}. All terms outside their natural ranges are zero.
For any surjective morphism of connected reduced projective varieties,
even with singularities, the pushforward on $Q_p$ is an open surjection
and its map on lattices has torsion cokernel
(Proposition~\ref{prop:compactdescent}).

For the period comparison, suppose that $X$ is smooth and $0\leq p<n$, and write $r=n-p$.
Let $J^{2r-1}(X)$ be the intermediate Jacobian
and $J_a^{2r-1}(X)$ its algebraic Abel--Jacobi image.
The Walker factorization is
\[
 A_p(X)\xrightarrow{\ \psi_W\ }J_W^{2r-1}(X)
 \xrightarrow{\ \alpha\ }J_a^{2r-1}(X),
\]
where $\alpha$ is an isogeny \cite{Walker,ACMV22}.
Denote the cycle realization of $\psi_W$ by $\beta_W$,
and its descent to $Q_p(X)$ by $\overline{\beta}_W$. Define
\[
 \mathcal{T}_p(X)=\ker\overline{\beta}_W,\quad
 K_p^{\mathrm{per}}(X)=\pi_1(\mathcal{T}_p(X),0),\quad
 F_p(X)=\ker\alpha.
\]
The group $\mathcal{T}_p(X)$ is a weak product of circles,
and $Q_p(X)\cong J_W^{2r-1}(X)\times\mathcal{T}_p(X)$ noncanonically
as topological groups \cite[Theorem~8.2]{HuClosures}.
For fixed codimension, write $K^{\mathrm{per},r}(X)=K_{n-r}^{\mathrm{per}}(X)$,
with value zero outside $1\leq r\leq n$.

Let $\mathcal{Z}_p(X)_{\mathrm{hom}}$ be the kernel of the integral cycle class map.
Define
\[
 \mathscr{E}_p(X)=\ker(\operatorname{AJ}|_{G_p(X)})/\operatorname{CR}_p(X),\quad
 \widetilde{\mathscr{E}}_p(X)=
 \ker(\operatorname{AJ}|_{\mathcal{Z}_p(X)_{\mathrm{hom}}})/\operatorname{CR}_p(X),
\]
and
\[
 \operatorname{Griff}_p(X)=\mathcal{Z}_p(X)_{\mathrm{hom}}/G_p(X),\quad
 \Gamma_p(X)=\ker\left(\operatorname{Griff}_p(X)
 \longrightarrow J^{2r-1}(X)/J_a^{2r-1}(X)\right),
\]
where the last map is induced by the Abel--Jacobi map.

\begin{theorem}
There are noncanonical topological group isomorphisms
\[
 \mathscr{E}_p(X)\cong\mathcal{T}_p(X)\times F_p(X),\quad
 \widetilde{\mathscr{E}}_p(X)\cong\mathcal{T}_p(X)\times\Delta_p(X)_{\mathrm{disc}},
\]
where $\Delta_p(X)=\pi_0\widetilde{\mathscr{E}}_p(X)$ is countable
and fits into a canonical exact sequence
\[
 0\longrightarrow F_p(X)\longrightarrow\Delta_p(X)
 \longrightarrow\Gamma_p(X)\longrightarrow0.
\]
For $p=1$ the two topological kernel quotients are stable birational
invariants. The same holds for $\mathscr{E}^3(X)=\mathscr{E}_{n-3}(X)$
and its fundamental group $K^{\mathrm{per},3}(X)$, with the convention
that a kernel quotient outside the range $0\leq p<n$ is zero.
\end{theorem}

The first decomposition is contained in the proof of
\cite[Corollary~8.3]{HuClosures}. Theorem~\ref{thm:fullkernel} describes
the additional components in the full kernel. Suzuki proved the stable
birational invariance of the finite isogeny kernels
\cite[Lemma~4.1]{SuzukiSmall}. We prove a correspondence statement
for the topological groups themselves. The actions on the two one-cycle
quotients and the transposed action on $\mathscr{E}^3$ factor through
zero-cycles over function fields (Theorem~\ref{thm:AJstablebirational}).

The residual group $\mathcal{T}_p(X)$ measures the difference
between the Hausdorff quotient and the Walker period quotient.
We say that \emph{Walker density} holds for $(X,p)$ if
\[
 \operatorname{CR}_p(X)=
 \ker\bigl(\beta_W:G_p(X)\longrightarrow J_W^{2r-1}(X)\bigr).
\]
By \cite[Theorem~8.2]{HuClosures}, this is equivalent to
$K_p^{\mathrm{per}}(X)=0$. Proposition~\ref{prop:fixedwalker} gives a
test involving only elements killed by two, namely
$(\ker\psi_W)[2]=D_p(X)[2]$. Proposition~\ref{prop:filtrationcomparison}
expresses the same condition using the second step of Saito's
correspondence filtration \cite[Section~4]{Saito}.
We also obtain a bound for the algebraic representative, the universal
regular quotient of $A_p(X)$ with values in an abelian variety.

\begin{theorem}
If $s_p(X)$ is finite, then $A_p(X)$ has an algebraic representative $B$.
The induced surjection $B\longrightarrow J_W^{2r-1}(X)$ has connected
kernel of dimension at most $\tfrac{1}{2}\operatorname{rank}K_p^{\mathrm{per}}(X)$.
In particular, the Walker map is universal among regular homomorphisms
if the residual rank is at most one.
\end{theorem}

See Corollary~\ref{cor:algebraicrepresentative} and Proposition~\ref{prop:comparisoncriterion}.
In particular, universal Walker density would contradict Kahn's
nonexistence conjecture for a product of an abelian threefold and an
elliptic curve \cite[Conjecture~1]{Kahn}. We explain this
implication in Section~\ref{sec:regular}. For every abelian fourfold $P$,
Proposition~\ref{prop:fourier} identifies $K_1^{\mathrm{per}}(P)$ with the
subgroup of $\Lambda_1(P)$ fixed by inversion.

Let $h$ be the first Chern class of an ample line bundle,
and let $L_h$ denote intersection with $h$.
Write $b_1(X)=\dim_{\mathbb{Q}}H_1(X,\mathbb{Q})$.
The Lefschetz standard conjecture $B(X)$ asserts that the inverses of the rational hard Lefschetz isomorphisms are induced by algebraic correspondences.
\begin{theorem}
For every smooth connected projective $n$-fold with $n\geq1$,
\[
 s_0(X)=s_{n-1}(X)=b_1(X),\quad s_j(X)\geq b_1(X)\quad(0\leq j<n).
\]
If $n\geq3$, then
\[
 s_j(X)\geq s_{n-2}(X)=2\dim J_a^3(X)\geq b_1(X)
 \quad(1\leq j\leq n-2).
\]
If Walker density holds in every degree and $B(X)$ holds,
then the ranks $s_p(X)$ for $0\leq p<n$ are finite, even, and satisfy
\[
 s_p(X)=s_{n-p-1}(X),\quad
 s_0(X)\leq\cdots\leq s_{\lfloor(n-1)/2\rfloor}(X).
\]
Under these two hypotheses,
for $0\leq p<n$ with $2p+1\geq n$ the homomorphism
\[
 L_h^{2p+1-n}:Q_p(X)\longrightarrow Q_{n-p-1}(X)
\]
is an isogeny of finite-dimensional real tori
and induces an isomorphism of rational lattices.
\end{theorem}

The unconditional bounds are Theorem~\ref{thm:lefschetzbounds}.
The conditional statement follows from Vial's coniveau comparison \cite[Lemmas~2.1 and~2.2]{Vial}
and Proposition~\ref{prop:conditionalduality}.
Its finite integral kernel can be nonzero,
even for the Picard--Albanese map of an elliptic ruled surface.

For one-cycles on a smooth stably rational projective $n$-fold $X$,
$n\geq2$, Theorem~\ref{thm:stablyrationalclosure} gives
\[
 Q_1(X)\cong J^{2n-3}(X),\quad
 \pi_1\operatorname{CR}_1(X)\cong H_3(X,\mathbb{Z})_{\mathrm{tors}},\quad
 \pi_m\operatorname{CR}_1(X)\cong H_{m+2}(X,\mathbb{Z})\quad(m\geq2).
\]
This is an application of  integral comparison for smooth rational varieties \cite[p.~2537]{Nie} 
and  structure theorem of \cite{HuClosures}.
The blow-up of $\mathbb{P}^4$ along a quartic K3 surface has $Q_1=0$ and $D_1\neq0$.

Our final main result provides a restriction obstruction
and a uniform family of singular rational examples.

\begin{theorem}
Let $i:S\hookrightarrow Y$ be a smooth connected divisor in a smooth projective threefold.
If the cohomological Gysin map satisfies
\[
 \ker\left(i_*:H^{2,0}(S)\longrightarrow H^{3,1}(Y)\right)\neq0,
\]
then the Chow restriction satisfies
\[
 \dim_{\mathbb{Q}}\left(
 \operatorname{CH}_0(S)_{\mathbb{Q}}/i^*\operatorname{CH}_1(Y)_{\mathbb{Q}}\right)=\mathfrak{c}.
\]
Now let $Y=(f=0)\subset\mathbb{P}^4$ be a smooth hypersurface of degree $d\geq4$
with smooth hyperplane section $S=Y\cap(x_0=0)$. Write $m(Y)$ for the
greatest common divisor of the degrees of the curves on $Y$.
The normal rational fourfold
\[
 X_f=(x_5f-x_0^{d+1}=0)\subset\mathbb{P}^5
\]
satisfies
\[
 \begin{aligned}
 &\operatorname{CH}^{\mathrm{Haus}}_1(X_f)\cong\mathbb{Z}\oplus\mathbb{Z}/m(Y)\mathbb{Z}
      \quad\text{with the discrete topology},\\
 &R_1(X_f)\subsetneq\operatorname{CR}_1(X_f)=G_1(X_f),\\
 &\dim_{\mathbb{Q}}D_1(X_f)_{\mathbb{Q}}=\mathfrak{c}.
 \end{aligned}
\]
The torsion subgroup of the first group is isomorphic to
$H^4(Y,\mathbb{Z})/\operatorname{cl}(\operatorname{CH}^2(Y))$,
where $\operatorname{cl}$ is the integral cycle class map.
\end{theorem}

Proposition~\ref{prop:restrictioncoker} uses a decomposition of the diagonal at the generic point. 
For the compactification introduced for quintics by \cite[Section~3.2]{HuIG}, 
Theorem~\ref{thm:fourfold} computes the
integral Chow quotient and the kernel of Hausdorffization.
By Paulsen's degree theorem \cite[Theorem~3 and Corollary~4]{Paulsen},
the torsion subgroup has order $d$ for very general $Y$ in a set of degrees
of positive density.

\section{Cycle spaces and Hausdorff Chow groups}\label{sec:preliminaries}

We use the conventions of the introduction. For a morphism $f$, we write
$f_{Q,p}$ and $f_{\Lambda,p}$ for the maps induced by proper pushforward on
$Q_p$ and $\Lambda_p$. A weak product of circles is the direct sum of copies
of $\mathbb{T}=\mathbb{R}/\mathbb{Z}$ with the final topology for its finite
coordinate tori. All homotopy groups are based at zero. We use the convention
$L_pH_{2p+m}(X)=\pi_m(\mathcal{Z}_p(X))$ for Lawson homology,
with cycle dimension $p$ and homotopy degree $m\geq0$. For a reduced projective variety of dimension $n$ we have
$G_n=R_n=\operatorname{CR}_n=Q_n=\Lambda_n=0$.
The grading on Chow rings is the codimension grading,
with the ordinary commutative product and no Koszul sign.

All singular homology groups have integral coefficients unless otherwise indicated.
We write $H_j(-,\mathbb{Z})=0$ for $j<0$, $b_j(X)=\dim_{\mathbb{Q}}H_j(X,\mathbb{Q})$,
and $h^{a,b}(X)=\dim_{\mathbb{C}}H^{a,b}(X)$ for smooth $X$.
We write $\operatorname{rank}B=\dim_{\mathbb{Q}}B_{\mathbb{Q}}$ and
denote the field with $\ell$ elements by $\mathbb{F}_{\ell}$ for each prime $\ell$.
We use $\mathrm{ind}$ for the indiscrete topology and $\simeq$ for homotopy equivalence,
and denote an Eilenberg--Mac Lane space by $K(B,j)$.
A lattice here means a free abelian group of at most countable rank.

For a smooth projective variety $X$,
the Albanese and Picard varieties are denoted by $\operatorname{Alb}(X)$ and $\operatorname{Pic}^0(X)$.
For a smooth projective curve $C$, let $J(C)=\operatorname{Pic}^0(C)$.
A superscript $0$ on a zero-cycle group denotes the kernel of the degree map.

\subsection{Closure structure}
Let $q_p:G_p(X)\longrightarrow Q_p(X)$ be the quotient map.
We use \cite[Lemma~2.1, Theorem~1.1 and Proposition~4.1]{HuClosures} in the form
\begin{equation}\label{eq:foundation}
 Q_p(X)\cong\mathop{\bigoplus}\nolimits_{j\in I}\mathbb{T},\quad
 G_p(X)\cong\operatorname{CR}_p(X)\times Q_p(X).
\end{equation}
Here $I$ is finite or countable. The first isomorphism is one of topological groups
and the second a homeomorphism over $Q_p(X)$. Both are noncanonical.
The map $q_p$ is a numerable principal bundle with a global continuous section.
The fiber is path connected, locally contractible, and of CW homotopy type.
The group $G_p(X)$ is open and closed in $\mathcal{Z}_p(X)$.
In particular,
\begin{gather}
 0\longrightarrow\pi_1\operatorname{CR}_p(X)\longrightarrow L_pH_{2p+1}(X)
 \xrightarrow{\ \kappa_p\ }\Lambda_p(X)\longrightarrow0,
 \quad\kappa_p=(q_p)_*,\label{eq:exact}
 \\
 \pi_m\operatorname{CR}_p(X)\xrightarrow{\ \sim\ }L_pH_{2p+m}(X)
 \quad(m\geq2).\label{eq:higher}
\end{gather}
Here $\kappa_p$ uses the identification of $\pi_1G_p(X)$ with
$\pi_1\mathcal{Z}_p(X)$. Compact subsets of the weak product lie in finite
coordinate tori. The group $Q_p(X)$ is compact precisely when $s_p(X)$
is finite \cite[Theorem~8.7]{HuClosures}. Proper pushforward, flat pullback
of fixed relative dimension and exterior product with a fixed cycle preserve
the closures, also for singular varieties \cite[Proposition~5.3]{HuClosures}.
For a smooth connected projective parameter variety $T$, \cite[Proposition~3.3]{HuClosures} gives
\begin{equation}\label{eq:zero-closure}
 \operatorname{CR}_0(T)=\ker\bigl(\mathcal{Z}_0(T)^0\longrightarrow\operatorname{Alb}(T)\bigr).
\end{equation}

\subsection{Periods and regular homomorphisms}

For smooth $X$ of dimension $n$ and $0\leq p<n$, write $r=n-p$.
The Hodge filtration is $F^aH^j(X,\mathbb{C})=\bigoplus_{u\geq a}H^{u,j-u}(X)$.
The classical intermediate Jacobian and its algebraic image are denoted by $J^{2r-1}(X)$ and $J_a^{2r-1}(X)$,
where
\[
 J^{2r-1}(X)=H^{2r-1}(X,\mathbb{C})/
 \bigl(F^rH^{2r-1}(X,\mathbb{C})+H^{2r-1}(X,\mathbb{Z})_{\mathrm{free}}\bigr).
\]
Write $J_W^{2r-1}(X)=J\bigl(N^{r-1}H^{2r-1}(X,\mathbb{Z}(r))\bigr)$ for the Walker Jacobian.
Here $N^{r-1}$ is integral coniveau,
defined by supports of codimension at least $r-1$,
and $\mathbb{Z}(r)=(2\pi i)^r\mathbb{Z}$.
For an integral Hodge structure $H$ of weight $-1$,
the convention is $J(H)=H_{\mathbb{C}}/(F^0H_{\mathbb{C}}+H_{\mathrm{free}})$,
where $H_{\mathbb{C}}=H\otimes\mathbb{C}$.
The usual Tate normalization identifies the homological and cohomological period lattices.

Write $\operatorname{AJ}$ for the classical Abel--Jacobi map, on cycles
or on Chow classes according to the domain. For the factorization
\begin{equation*}
 \operatorname{AJ}|_{A_p(X)}=\alpha\circ\psi_W
\end{equation*}
we use \cite[Corollary~5.9]{Walker} and
\cite[Theorem~1.1 and Corollary~2.6]{SuzukiFactor}.
The map $\psi_W$ is a surjective regular homomorphism.
Its composite with $G_p(X)\longrightarrow A_p(X)$ is $\beta_W$.
Set $\beta_a=\alpha\circ\beta_W$ and
$\overline{\beta}_a=\alpha\circ\overline{\beta}_W$ on $Q_p(X)$.
Let $\Phi_{p,k}:L_pH_k(X)\longrightarrow H_k(X,\mathbb{Z})$ be the cycle map,
and let $\overline{\Phi}_{p,2p+1}$ be its composition with the torsion free quotient.
Write $L_{W,p}(X)=H_1(J_W^{2r-1}(X),\mathbb{Z})$
and let $\rho_{W,p}:\Lambda_p(X)\longrightarrow L_{W,p}(X)$
be the map on fundamental groups induced by $\overline{\beta}_W$.
The integral comparison \cite[Theorem~8.2]{HuClosures},
using \cite[Proposition~2.8]{Walker},
gives
\begin{gather}
 \rho_{W,p}\text{ is surjective},\quad
 \iota_{W,p}\rho_{W,p}\kappa_p=\overline{\Phi}_{p,2p+1},\label{eq:walkerperiod}\\
 K_p^{\mathrm{per}}(X)\cong
 \frac{\ker\overline{\Phi}_{p,2p+1}}{\operatorname{im}\bigl(\pi_1\operatorname{CR}_p(X)\longrightarrow L_pH_{2p+1}(X)\bigr)},\nonumber
 \\
 Q_p(X)\cong J_W^{2r-1}(X)\times\mathcal{T}_p(X),\quad
 \mathcal{T}_p(X)=\ker\overline{\beta}_W,\quad
 \pi_1\mathcal{T}_p(X)=K_p^{\mathrm{per}}(X),\label{eq:walkersplitting}
\end{gather}
where $\iota_{W,p}:L_{W,p}(X)\hookrightarrow H_{2p+1}(X,\mathbb{Z})_{\mathrm{free}}$ is the period inclusion
and $\mathcal{T}_p(X)$ is a weak product of circles.
The splitting is in the category of topological groups.

For later reference, set
\begin{equation*}
 H=H_{2p+1}(X,\mathbb{Z}),\quad N=\operatorname{im}\Phi_{p,2p+1},\quad
 \overline{H}=H/H_{\mathrm{tors}},\quad
 \overline{N}=\operatorname{im}(N\longrightarrow\overline{H}).
\end{equation*}
The saturation is $\overline{N}^{\mathrm{sat}}=(\overline{N}\otimes\mathbb{Q})\cap\overline{H}$,
with the intersection taken in $\overline{H}\otimes\mathbb{Q}$.
We use the canonical identification
\begin{equation}\label{eq:component-saturation}
 F_p(X)\cong\overline{N}^{\mathrm{sat}}/\overline{N}
\end{equation}
from \cite[Corollary~8.3]{HuClosures},
where it is deduced from \cite[Corollary~5.9 and Remark~5.10]{Walker}.
In terms of $H/N$ one must divide $(H/N)_{\mathrm{tors}}$ by the image of
$H_{\mathrm{tors}}$.

Regular homomorphisms have continuous realizations on cycles.
For a surjective regular homomorphism injective on torsion, the kernel
on cycles is $\operatorname{CR}_p(X)$ \cite[Lemma~6.1 and Theorem~6.2]{HuClosures}.
In particular,
\begin{equation}\label{eq:classical}
 Q_0(X)\cong\operatorname{Alb}(X),\quad
 Q_{n-1}(X)\cong\operatorname{Pic}^0(X),\quad
 Q_{n-2}(X)\cong J_a^3(X)\quad(n\geq3),
\end{equation}
as specified by \cite[Corollary~6.3]{HuClosures}.

\subsection{Divisibility and torsion of prescribed order}

For a fixed projective embedding, let $C_{p,d}(X)$ denote the Chow variety
of effective $p$-cycles of degree $d$. For $e\geq0$ let
\[
 K_{p,e}=\operatorname{im}\left(
 \coprod_{a+b\leq e}C_{p,a}(X)\times C_{p,b}(X)
 \longrightarrow\mathcal{Z}_p(X),\quad (u,v)\longmapsto u-v\right).
\]
The Chow topology is the final topology for these compact Hausdorff stages.
Finite products of cycle groups have the final topology for the products
of their stages \cite[Section~2]{HuClosures}.

\cite[Lemma~8.8 and the discussion following Theorem~8.9]{HuClosures}
lifts primary torsion from $Q_p(X)$ to $A_p(X)$ and points out that the
order of a lift requires a separate argument. The key is to test closedness
of the multiples of $D_p(X)$ on smooth projective parameter spaces.

\begin{theorem}\label{thm:divisibility}
Let $X$ be a connected reduced projective variety and $0\leq p\leq\dim X$.
The group $D_p(X)$ is divisible. For every integer $N\geq1$ there is an exact sequence
\begin{equation}\label{eq:fixedorder}
 0\longrightarrow D_p(X)[N]\longrightarrow A_p(X)[N]
 \longrightarrow Q_p(X)[N]\longrightarrow0
\end{equation}
and one has the equality of subgroups of $\mathcal{Z}_p(X)$
\[
 \overline{\{z:Nz\in R_p(X)\}}=\{z:Nz\in\operatorname{CR}_p(X)\}.
\]
\end{theorem}
\begin{proof}
Write $A=A_p(X)$, $D=D_p(X)$ and $Q=Q_p(X)$. Let $\lambda:G_p(X)\longrightarrow A$
and $\overline{q}:A\longrightarrow Q$ be the natural maps.
The assertion is immediate for $p=\dim X$, so assume $p<\dim X$.
Fix $N\geq1$. We will show that $\lambda^{-1}(ND)$ is closed in $G_p(X)$.

Let $T$ be smooth connected projective and let $f,g$ be morphisms
from $T$ to Chow varieties of effective $p$-cycles on $X$. Choose a base point $t_0\in T$.
Set $w(t)=f(t)-g(t)$ and suppose $w(T)\subset G_p(X)$.
By \cite[Lemma~3.5]{HuClosures} applied to each family, 
evaluation on
the space of zero-cycles with degree zero induces a homomorphism
$\Gamma:\operatorname{CH}_0(T)^0\longrightarrow A$ satisfying
\[
 \Gamma([t]-[t_0])=\lambda(w(t)-w(t_0)),\quad
 \overline{q}\Gamma=\alpha_T a_T,
\]
where $a_T:\operatorname{CH}_0(T)^0\longrightarrow\operatorname{Alb}(T)$
is the Albanese map and $\alpha_T:\operatorname{Alb}(T)\longrightarrow Q$
is a continuous homomorphism.

The Albanese map is surjective, and its kernel is divisible. Indeed, divide a class in the kernel
by $N$ in the divisible group $\operatorname{CH}_0(T)^0$
\cite[Example~19.1.2]{Fulton}. The Albanese image of this lift is killed
by $N$. By Roitman's theorem \cite{Roitman} we can subtract an $N$-torsion class with the same image. 
Thus, $\Gamma(\ker a_T)\subset ND$.
Consequently $\Gamma$ modulo $ND$ induces an abstract homomorphism
\[
 h:\operatorname{Alb}(T)\longrightarrow A/ND.
\]
Let $M=\ker\alpha_T$. The definitions give
\[
 NM\subset\ker h\subset M.
\]
Indeed, for $u\in M$ choose $v$ with $a_T(v)=u$. Then $\Gamma(v)\in D$,
so $h(Nu)=0$. The other inclusion follows by reducing modulo $D$.
Since $Q$ is Hausdorff, $M$ is a closed subgroup of a compact real torus.
It has finitely many components and its identity component $M^0$ is a torus.
Thus $M^0=NM^0\subset\ker h$, so $\ker h$ is a finite union of closed
components of $M$.

If the locus $\{t:\lambda(w(t))\in ND\}$ is nonempty, choose $t_0$ in it.
The locus is then the inverse image of $\ker h$ under the Albanese morphism
$t\longmapsto a_T([t]-[t_0])$, hence is closed.
For each $e$, the inverse image of $G_p(X)$ in the presentation of
$K_{p,e}$ is open and closed. It is a union of algebraic irreducible
components since each is analytically connected. Resolve these components
with their reduced structures. The disjoint union of the projective resolutions
maps onto $K_{p,e}\cap G_p(X)$ by a quotient map since the source is compact
and the target Hausdorff. On each resolution the map has the form $w$ above. The closedness just proved
therefore holds on each stage. Since $G_p(X)$ is closed in the cycle
space, the final topology proves that $\lambda^{-1}(ND)$ is closed.
It contains $R_p(X)$ and is contained in $\operatorname{CR}_p(X)$,
so it equals $\operatorname{CR}_p(X)$. Hence $ND=D$.

Applying the snake lemma to multiplication by $N$ on the sequence
$0\longrightarrow D\longrightarrow A\longrightarrow Q\longrightarrow0$
gives \eqref{eq:fixedorder}. Finally, if $Nz\in\operatorname{CR}_p(X)$,
choose $w\in\operatorname{CR}_p(X)$ with $N(z-w)\in R_p(X)$ by divisibility
of $D$. Since $w\in\overline{R_p(X)}$, the cycle $z$ is in the asserted
closure. The other inclusion follows by continuity of multiplication by $N$.
\end{proof}

For a weak product of circles $P$, there is a natural isomorphism
\begin{equation}\label{eq:torusN}
 P[N]\xrightarrow{\ \sim\ }\pi_1(P,0)/N\pi_1(P,0).
\end{equation}
It sends $x$ to the class modulo $N$ of the loop $N\gamma$ for any
path $\gamma$ from $0$ to $x$. This is the usual lattice identification
on a finite torus, and every path or homotopy lies in a finite coordinate torus.
Consequently for any prime $\ell$, \eqref{eq:fixedorder} gives
\[
 \dim_{\mathbb{F}_{\ell}}A_p(X)[\ell]
 =\dim_{\mathbb{F}_{\ell}}D_p(X)[\ell]+s_p(X)
\]
with cardinal addition. In particular, if the left side is finite, then
the entire $\ell$-primary subgroup of $D_p(X)$ is a direct sum of
$\dim_{\mathbb{F}_{\ell}}A_p(X)[\ell]-s_p(X)$ copies of the Pr\"ufer
group $\mathbb{Z}[1/\ell]/\mathbb{Z}$ by the classification of divisible
abelian groups.

\subsection{The full Hausdorff quotient}

\begin{proposition}\label{prop:fullhausdorff}
For a connected projective variety $X$, possibly singular,
and $0\leq p<\dim X$,
there is a noncanonical isomorphism of topological groups
\begin{equation}\label{eq:fullhausdorff}
 \operatorname{CH}^{\mathrm{Haus}}_p(X)
 \cong Q_p(X)\times\bigl(L_pH_{2p}(X)\bigr)_{\mathrm{disc}},
\end{equation}
where the second factor has the discrete topology.
Thus, all its components are open and homeomorphic to $Q_p(X)$.
\end{proposition}
\begin{proof}
By \cite[Lemma~2.1]{HuClosures}, $\mathcal{Z}_p(X)/G_p(X)$ is the discrete group $L_pH_{2p}(X)$.
Hence $Q_p(X)$ is open in $\operatorname{CH}^{\mathrm{Haus}}_p(X)$
and occurs in the exact sequence
\[
0\longrightarrow Q_p(X)\longrightarrow\operatorname{CH}^{\mathrm{Haus}}_p(X)
\longrightarrow L_pH_{2p}(X)\longrightarrow0.
\]
The weak torus description makes $Q_p(X)$ divisible.
Therefore, the injectivity criterion for abelian groups \cite[Tag 01D7]{Stacks} splits this sequence algebraically.
A section from the discrete quotient is continuous,
and the induced group isomorphism restricts to a translation homeomorphism on every open component.
This proves \eqref{eq:fullhausdorff}.
\end{proof}

\begin{proposition}\label{prop:chowtopology}
For a connected projective variety $X$ and $0\leq p<\dim X$, the map
\[
 \eta_p:\operatorname{CH}_p(X)_{\mathrm{Chow}}
 \longrightarrow\operatorname{CH}^{\mathrm{Haus}}_p(X)
\]
is the universal Hausdorff quotient of topological groups.
Its kernel is $D_p(X)$, the closure of the zero class, with the indiscrete topology.
Every open subset of $\operatorname{CH}_p(X)_{\mathrm{Chow}}$
is the inverse image of an open subset under $\eta_p$.
Every set theoretic section of $\eta_p$ is continuous.
A section taking zero to zero is a based homotopy inverse.
In particular, noncanonically as topological abelian groups,
\begin{equation}\label{eq:chowtopologicalproduct}
 \operatorname{CH}_p(X)_{\mathrm{Chow}}
 \cong D_p(X)_{\mathrm{ind}}
 \times Q_p(X)\times\bigl(L_pH_{2p}(X)\bigr)_{\mathrm{disc}}.
\end{equation}
Consequently,
\begin{equation}\label{eq:chowhomotopy}
 \begin{split}
 \pi_0\operatorname{CH}_p(X)_{\mathrm{Chow}}&=L_pH_{2p}(X),\\
 \pi_1\bigl(\operatorname{CH}_p(X)_{\mathrm{Chow}},0\bigr)&\cong\Lambda_p(X),\\
 \pi_m\bigl(\operatorname{CH}_p(X)_{\mathrm{Chow}},0\bigr)&=0\quad(m\geq2).
 \end{split}
\end{equation}
Moreover, $R_p(X)$ is closed if and only if $D_p(X)=0$,
equivalently if and only if the topological Chow group is Hausdorff.
\end{proposition}
\begin{proof}
The open quotient map $\mathcal{Z}_p(X)\longrightarrow\operatorname{CH}_p(X)_{\mathrm{Chow}}$
identifies the closure of the zero class with $D_p(X)$.
The separation theorem for topological groups \cite[Theorem~6.11]{Pirttimaki}
identifies its cosets with the classes of topologically indistinguishable points.
Thus $D_p(X)$ is indiscrete, all open sets are $D_p(X)$-saturated,
and $\eta_p$ is the universal Hausdorff quotient.

By Theorem~\ref{thm:divisibility} and \cite[Tag 01D7]{Stacks}, the kernel
is injective as an abelian group. Choose a group section $s$ of $\eta_p$.
The description of open sets makes $s$ continuous and makes
\[
(d,h)\longmapsto d+s(h)
\]
a topological group isomorphism from $D_p(X)_{\mathrm{ind}}\times\operatorname{CH}^{\mathrm{Haus}}_p(X)$
onto $\operatorname{CH}_p(X)_{\mathrm{Chow}}$.
The indiscrete factor admits a contraction fixing zero. Any two sections
preserving zero are homotopic through based maps by contracting their
difference in this factor.
Proposition~\ref{prop:fullhausdorff} and \eqref{eq:foundation}
now give \eqref{eq:chowtopologicalproduct} and \eqref{eq:chowhomotopy}.
The closedness criterion follows from $\ker\eta_p=D_p(X)$.
\end{proof}

\begin{corollary}
Let $X$ be connected projective and $0\leq p<\dim X$.
If $\dim_{\mathbb{Q}}A_p(X)_{\mathbb{Q}}<\mathfrak{c}$,
then $Q_p(X)=\Lambda_p(X)=0$ and $\operatorname{CR}_p(X)=G_p(X)$.
Under this hypothesis, $R_p(X)$ is closed exactly when $A_p(X)=0$.
In particular, finite generation of $\operatorname{CH}_p(X)$ implies $R_p(X)=G_p(X)$.
\end{corollary}
\begin{proof}
If $Q_p(X)\neq0$, a coordinate circle is a direct summand of its underlying abelian group.
Since $\mathbb{T}\otimes\mathbb{Q}\cong\mathbb{R}/\mathbb{Q}$ has dimension $\mathfrak{c}$,
so does $Q_p(X)\otimes\mathbb{Q}$.
This contradicts the surjection from $A_p(X)\otimes\mathbb{Q}$.
The closedness assertion follows because then $D_p(X)=A_p(X)$.
Finally, $A_p(X)$ is divisible by the curve presentation \cite[Equation~(2.2)]{HuClosures}.
If it is a subgroup of a finitely generated abelian group,
it is both finitely generated and divisible, hence zero.
\end{proof}

\section{Intersection products and correspondences}\label{sec:intersection}

In this section $X$ is smooth and projective.
Write $K_e^i=K_{n-i,e}$ for the bounded stages of $\mathcal{Z}^i(X)$.
We recall the precise form of bounded moving needed below.
Suppose $i+j\leq n$. Fix $e,f$ and set $b=\max\{1,e,f\}$.
By \cite[Theorem~3.1(a)--(d) and Corollary~3.3]{FL98}, a nonzero parameter
in the prescribed open subset of $\mathbb{P}^1$ gives two continuous
additive maps $\Psi^+,\Psi^-$ on effective cycles of codimension $j$.
For every such $v$ of degree at most $f$, both $\Psi^+(v)$ and $\Psi^-(v)$
meet every effective cycle of codimension $i$ and degree at most $e$
properly. Here we use the degree bound $b$ and the smoothness of $X$.
Moreover, $\Psi^+(v)-\Psi^-(v)$ is rationally equivalent to $v$.

\begin{theorem}\label{thm:chowringcontinuous}
For all $i,j$ the usual intersection product is jointly continuous,
\begin{equation}\label{eq:chowjointproduct}
 \operatorname{CH}^i(X)_{\mathrm{Chow}}\times
 \operatorname{CH}^j(X)_{\mathrm{Chow}}
 \longrightarrow\operatorname{CH}^{i+j}(X)_{\mathrm{Chow}}.
\end{equation}
Consequently $D^*(X)=\bigoplus_iD^i(X)$ is a graded ideal of $\operatorname{CH}^*(X)$, and
\begin{equation}\label{eq:hausdorffring}
 \operatorname{CH}^*_{\mathrm{Haus}}(X)
 =\bigoplus_{i=0}^n \mathcal{Z}^i(X)/\operatorname{CR}^i(X)
\end{equation}
is a Hausdorff commutative graded topological ring,
with the finite product topology on its graded pieces.
\end{theorem}
\begin{proof}
The assertion is immediate for $i+j>n$. Otherwise let
$\gamma_i:\mathcal{Z}^i(X)\longrightarrow\operatorname{CH}^i(X)_{\mathrm{Chow}}$
denote the quotient map. Present $w\in K_e^i$ and $z\in K_f^j$ by
$w=u^+-u^-$ and $z=v^+-v^-$ in the bounded presentations above.
On their product the expression
\[
 (u^+-u^-)\cdot
 \bigl(\Psi^+(v^+)-\Psi^-(v^+)-\Psi^+(v^-)+\Psi^-(v^-)\bigr)
\]
is a sum of eight signed proper intersections, each varying continuously
\cite[proof of Theorem~3.5]{FL98}. The Chow class of the sum is
$\gamma_i(w)\gamma_j(z)$ by \cite[Theorem~3.4]{FL98}.
The map from the product of the presentations onto $K_e^i\times K_f^j$
is a quotient map, since the source is compact and the target Hausdorff.
Thus, the product with values in the Chow group is continuous on each
pair of stages. These maps agree on overlaps because they compute the
same Chow product. The final topology gives continuity on the product
of the cycle spaces. As $\gamma_i\times\gamma_j$ is an open surjection,
this proves \eqref{eq:chowjointproduct}.

The closure of zero in a topological ring is an ideal.
Proposition~\ref{prop:chowtopology} identifies it with $D^*(X)$.
The multiplication descends through the open quotient maps to \eqref{eq:hausdorffring},
with its usual Chow ring identities.
\end{proof}

\subsection{Adequacy and correspondences}
We use Samuel's conditions for an adequate equivalence
\cite[Section~1, p.~470]{Samuel}. The relation must be additive
and allow a representative meeting any prescribed finite family of cycles
properly. It must also respect correspondences. If $z$ is equivalent to
zero on $X$ and $\Gamma$ on $X\times Y$ meets $z\times Y$ properly, then
$(\operatorname{pr}_Y)_*((z\times Y)\cdot\Gamma)$ must be equivalent to
zero on $Y$. Proper intersection requires disjoint supports when the
expected dimension is negative.

\begin{theorem}\label{thm:adequacy}
On smooth complex projective varieties,
the relation
\[
 z\equiv_{\operatorname{CR}}z'
 \quad\Longleftrightarrow\quad z-z'\in\operatorname{CR}_p(X)
\]
is an adequate equivalence.
It is preserved by proper pushforward, flat pullback, exterior product,
and the action of every algebraic correspondence between smooth projective varieties.
\end{theorem}
\begin{proof}
We verify the three requirements of adequacy in turn.
The closure of a subgroup is a subgroup, which gives additivity.
Since $R_p(X)\subset\operatorname{CR}_p(X)$,
the usual Chow moving lemma provides representatives in a closure equivalence class
meeting any finite collection of cycles properly.
Proper pushforward, flat pullback,
and exterior product with a fixed cycle are continuous on cycle spaces
and preserve rational equivalence, hence preserve its closure \cite[Proposition~5.3]{HuClosures}.

By Theorem~\ref{thm:chowringcontinuous},
multiplication by a fixed Chow class is continuous
and sends the closure of zero into itself.
For smooth projective $X,Y$,
let $\Gamma\in\operatorname{CH}^{\dim X+s}(X\times Y)$ be a correspondence of degree $s$,
and let $\operatorname{pr}_X,\operatorname{pr}_Y$ be the projections.
For $a\in\operatorname{CH}^i(X)$, its action is given by
\[
 \Gamma_*(a)=(\operatorname{pr}_Y)_*
 \bigl(\operatorname{pr}_X^*a\cdot\Gamma\bigr).
\]
The resulting homomorphism is continuous
from $\operatorname{CH}^i(X)_{\mathrm{Chow}}$ to $\operatorname{CH}^{i+s}(Y)_{\mathrm{Chow}}$
and sends $D^i(X)$ into $D^{i+s}(Y)$.
Equivalently, it respects closure equivalence on cycle representatives.
This proves the remaining adequacy condition.
In particular, graph correspondences give the usual pullbacks between smooth projective varieties.
\end{proof}

\begin{theorem}\label{thm:squarezero}
The algebraically trivial subgroup $Q^*(X)\subset\operatorname{CH}^*_{\mathrm{Haus}}(X)$
is a graded ideal and satisfies
\begin{equation}\label{eq:Qsqzero}
 Q^i(X)Q^j(X)=0.
\end{equation}
Equivalently, $A^i(X)A^j(X)\subset D^{i+j}(X)$.
There is an exact sequence of commutative graded topological rings
\begin{equation}\label{eq:squarezeroextension}
 0\longrightarrow Q^*(X)\longrightarrow\operatorname{CH}^*_{\mathrm{Haus}}(X)
 \longrightarrow\operatorname{CH}^*(X)/A^*(X)\longrightarrow0,
\end{equation}
with square-zero kernel and discrete quotient.
\end{theorem}
\begin{proof}
Algebraic equivalence is adequate,
so $A^*(X)$ is an ideal in the ordinary Chow ring.
Its image $Q^*(X)$ is therefore an ideal. Each $Q^j(X)$ is divisible,
and its torsion points are dense on each finite coordinate torus, by \eqref{eq:foundation}.

If $x\in Q^i(X)$ is killed by $N\geq1$ and $y\in Q^j(X)$, choose $y'$ with $Ny'=y$.
Biadditivity gives
\[
 xy=x(Ny')=(Nx)y'=0.
\]
For fixed $y$, continuity and the Hausdorff property extend this equality
from the dense torsion points of every finite coordinate torus to all of $Q^i(X)$.
Every point lies in such a torus, proving \eqref{eq:Qsqzero}.
Finally, $G^i(X)$ is open in $\mathcal{Z}^i(X)$,
so the quotient by algebraic equivalence is discrete.
This gives \eqref{eq:squarezeroextension}.
\end{proof}

\begin{corollary}\label{cor:correspondences}
For connected smooth projective varieties define
\[
 \operatorname{Corr}_{\operatorname{CR}}(X,Y)
 =\operatorname{CH}^{\dim X}_{\mathrm{Haus}}(X\times Y),\quad
 \operatorname{Corr}_{\mathrm{alg}}(X,Y)
 =\operatorname{CH}^{\dim X}(X\times Y)/A^{\dim X}(X\times Y).
\]
With the usual composition,
these are categories enriched in abelian groups.
Their formal additive envelopes are additive categories.
The quotient functor is surjective on morphism groups,
its kernel is a square-zero ideal, and composition
before passage to algebraic equivalence is jointly continuous.
\end{corollary}
\begin{proof}
For correspondences $a:X\longrightarrow Y$ and $b:Y\longrightarrow Z$,
the composition is
\[
 b\circ a=(\operatorname{pr}_{XZ})_*
 \bigl(\operatorname{pr}_{XY}^*a\cdot\operatorname{pr}_{YZ}^*b\bigr).
\]
Theorem~\ref{thm:adequacy} makes this operation well defined.
Flat pullback, Theorem~\ref{thm:chowringcontinuous},
and proper pushforward give joint continuity.
If $a,b$ lie in the kernel,
both pullbacks are algebraically trivial,
so their product is zero modulo the closure by Theorem~\ref{thm:squarezero}.
The composite is therefore zero.
Diagonals supply identities,
and the standard projection formula gives associativity.
Passing to finite formal direct sums supplies biproducts
and extends the square-zero assertion entrywise to matrices of correspondences.
\end{proof}

\subsection{Lifting projectors and isomorphisms}
Let $\mathcal{C}_{\operatorname{CR}}$ and $\mathcal{C}_{\mathrm{alg}}$
be the additive envelopes of the correspondence categories in Corollary~\ref{cor:correspondences}.
Thus, their objects are finite formal direct sums of connected smooth projective varieties.
Write
\[
 \mathcal{I}(M,N)=\ker\left(
 \operatorname{Hom}_{\mathcal{C}_{\operatorname{CR}}}(M,N)
 \longrightarrow\operatorname{Hom}_{\mathcal{C}_{\mathrm{alg}}}(M,N)\right).
\]
The equality $\mathcal{I}^2=0$ means that
every composite of two composable morphisms in this ideal is zero.
A projector is an idempotent endomorphism.

\begin{corollary}
The quotient functor $\mathcal{C}_{\operatorname{CR}}\longrightarrow\mathcal{C}_{\mathrm{alg}}$ has the following properties.
\begin{enumerate}
\item
Every finite family of pairwise orthogonal projectors
summing to the identity in
$\operatorname{End}_{\mathcal{C}_{\mathrm{alg}}}(M)$
lifts to such a family in
$\operatorname{End}_{\mathcal{C}_{\operatorname{CR}}}(M)$.
Any two lifts of the same labelled family are simultaneously conjugate by an automorphism in $1+\mathcal{I}(M,M)$.
\item
Every morphism whose image is an isomorphism is already an isomorphism.
In particular,
every isomorphism in $\mathcal{C}_{\mathrm{alg}}$ lifts to an isomorphism in $\mathcal{C}_{\operatorname{CR}}$.
\item
After taking idempotent completions,
the induced functor is full, essentially surjective and conservative.
It induces a bijection on isomorphism classes of objects.
\end{enumerate}
All assertions hold with integral coefficients.
\end{corollary}
\begin{proof}
Apply \cite[Chapter~I, Exercise~2.2(i)]{Weibel} to the square-zero
ideal in the endomorphism ring of $M$. After lifting the first projector
$e$, apply the same result in the corner ring with identity $1-e$.
For conjugacy, first align the lifts of $e$ and then conjugate in this
corner, extending each conjugation by the identity on $e$.
This proves (i) by induction. If $a:M\longrightarrow N$ lifts an
isomorphism, lift its inverse to $b:N\longrightarrow M$. Both $ba$ and
$ab$ are units by \cite[Chapter~I, Exercise~1.12(i)]{Weibel}, proving (ii).

For (iii), an object of the idempotent completion is a pair $(M,e)$,
and a morphism $(M,e)\longrightarrow(N,f)$ satisfies $a=fae$.
Part (i) lifts objects.
Replacing an arbitrary lift of a morphism by $fae$ proves fullness.
The kernel still has square zero,
so (ii) gives conservativity and the bijection on isomorphism classes.
These arguments use integral coefficient rings.
\end{proof}

\subsection{Correspondence actions on the quotient lattices}\label{sec:lattice}

We use the embedding independence and proper functoriality established
in \cite[Proposition~5.3 and Section~8.1]{HuClosures}. By
\eqref{eq:foundation} the ranks $s_p$ determine the abstract isomorphism
types of $Q_p$ and $\Lambda_p$. We now consider the maps between them.

\begin{theorem}\label{thm:algebraiccorrespondences}
Let $X,Y$ be smooth connected projective varieties.
A correspondence $\Gamma$ of degree $s$
induces a continuous homomorphism and a lattice homomorphism
\[
 \Gamma_Q:Q^i(X)\longrightarrow Q^{i+s}(Y),\quad
 \Gamma_{\Lambda}:\Lambda^i(X)\longrightarrow\Lambda^{i+s}(Y).
\]
Both depend only on the class of $\Gamma$ modulo algebraic equivalence,
and are additive and compatible with composition.

For degree zero correspondences these constructions extend additively,
and the lattice functor extends to the idempotent completion of $\mathcal{C}_{\mathrm{alg}}$.
Moreover, $\Lambda^*(X)=\bigoplus_i\Lambda^i(X)$ is a graded module
over $\operatorname{CH}^*(X)/A^*(X)$, via multiplication by fixed Chow classes.
\end{theorem}
\begin{proof}
Theorem~\ref{thm:adequacy} gives the continuous operation on Hausdorff Chow groups.
A correspondence preserves algebraic triviality, so it restricts to $\Gamma_Q$.
Let $a\in A^i(X)$ represent a class in $Q^i(X)$
and let $\Gamma-\Gamma'$ be algebraically trivial.
On $X\times Y$, both $\operatorname{pr}_X^*a$ and $\Gamma-\Gamma'$ are algebraically trivial.
Theorem~\ref{thm:squarezero} gives
\[
 \operatorname{pr}_X^*a\cdot(\Gamma-\Gamma')
 \in D^{\dim X+i+s}(X\times Y).
\]
Proper pushforward sends this group into $D^{i+s}(Y)$.
Hence $\Gamma_Q=\Gamma'_Q$.
Taking fundamental groups proves the lattice assertion.
Additivity and composition follow from the corresponding Chow operations.
Finally, the image and kernel of an idempotent on a lattice
are complementary free subgroups of at most countable rank.
Sending $(M,e)$ to the image of the induced idempotent
therefore defines the stated extension to the idempotent completion.
Multiplication by an algebraically trivial class annihilates $Q^*(X)$ by Theorem~\ref{thm:squarezero},
so the induced multiplication on fundamental groups factors through $\operatorname{CH}^*(X)/A^*(X)$.
The ring identities give the module laws. All coefficient groups are integral.
\end{proof}

\begin{corollary}\label{cor:connectedautomorphisms}
Let $X,Y$ be smooth connected projective varieties
and let $f_t:X\longrightarrow Y$ vary in an algebraic family over a smooth connected parameter variety.
The induced proper pushforward homomorphisms on $Q_p$ and $\Lambda_p$ are independent of $t$.
In particular, $\operatorname{Aut}^0(X)$,
the identity component of the automorphism group,
acts trivially on every $Q_p(X)$ and $\Lambda_p(X)$.
Thus the automorphism action on $\boldsymbol{\Lambda}(X)$ factors
through $\operatorname{Aut}(X)/\operatorname{Aut}^0(X)$.
\end{corollary}
\begin{proof}
The graphs form a flat family of cycles on $X\times Y$ since their
total space is isomorphic to the product of the parameter variety with $X$.
Graphs over two parameter points are algebraically equivalent,
using chains of curves in the connected parameter space.
Apply Theorem~\ref{thm:algebraiccorrespondences}.
For $\operatorname{Aut}^0(X)$,
compare each graph with the diagonal in the algebraic family furnished by the group action.
\end{proof}

\begin{proposition}\label{prop:descent}
Let $f:Y\longrightarrow X$ be a surjective morphism of smooth connected projective varieties,
and let $e=\dim Y-\dim X$.
Choose an ample divisor class $h$ on $Y$,
and define $d>0$ by $f_*(h^e\cap[Y])=d[X]$.
For every $0\leq p<\dim X$, the operation
\[
 \tau_f(a)=h^e\cdot f^*a
\]
induces continuous homomorphisms $\tau_{f,Q,p}:Q_p(X)\longrightarrow Q_p(Y)$ and homomorphisms $\tau_{f,p}:\Lambda_p(X)\longrightarrow\Lambda_p(Y)$ satisfying
\begin{equation}\label{eq:latticetransfer}
 f_{Q,p}\tau_{f,Q,p}=d\operatorname{id},\quad
 f_{\Lambda,p}\tau_{f,p}=d\operatorname{id}.
\end{equation}
Consequently, $f_{Q,p}$ is surjective, $\tau_{f,p}$ is injective,
the cokernel of $f_{\Lambda,p}$ is annihilated by $d$,
and $f_{\Lambda,p}\otimes\mathbb{Q}$ is split surjective.
In particular,
\[
 \operatorname{rank}\Lambda_p(X)\leq\operatorname{rank}\Lambda_p(Y),
\]
where countably infinite rank is permitted.
When $f$ is generically finite, $e=0$ and $d=\deg f$.
If $d=1$, the lattice surjection has an integral splitting.
\end{proposition}
\begin{proof}
Chow pullback between smooth varieties
and multiplication by $h^e$ are correspondence operations,
continuous on the Chow quotient by
Theorems~\ref{thm:chowringcontinuous} and~\ref{thm:adequacy}.
They preserve algebraic equivalence and $D$,
and hence define $\tau_{f,Q,p}$ with values in $Q_p(Y)$.
The projection formula gives $f_*\tau_f(a)=da$ on Chow groups,
and therefore on $Q_p$ and on its fundamental group.
Multiplication by $d$ is surjective on a weak product of circles,
which proves surjectivity of $f_{Q,p}$.
Since $\Lambda_p(X)$ is torsion free,
the second identity makes $\tau_{f,p}$ injective and kills the cokernel of $f_{\Lambda,p}$ by $d$.
The map $d^{-1}(\tau_{f,p}\otimes\mathbb{Q})$ is the asserted rational section.
None of these conclusions assumes compactness of either quotient.
\end{proof}

A surjective map on $Q_p$ need not be surjective on integral lattices.
For example, multiplication by $N\geq2$ on an elliptic curve induces multiplication by $N$ on $\Lambda_0\cong\mathbb{Z}^2$,
whose cokernel is $(\mathbb{Z}/N\mathbb{Z})^2$.
This is compatible with the degree bound $d=N^2$ in Proposition~\ref{prop:descent}.

\begin{corollary}\label{cor:galoisisogeny}
Let $f:Y\longrightarrow X$ be a finite \'etale Galois morphism of smooth connected projective varieties,
with group $G$ and degree $d$.
Pullback induces
\begin{equation*}
 \Lambda_p(X)\otimes\mathbb{Z}[1/d]
 \xrightarrow{\ \sim\ }
 \bigl(\Lambda_p(Y)\otimes\mathbb{Z}[1/d]\bigr)^G
\end{equation*}
for every $p$.
If $f:A\longrightarrow B$ is an isogeny of complex abelian varieties,
both induced lattice maps are injective with cokernels annihilated by $d=\deg f$,
and they become isomorphisms over $\mathbb{Q}$.
Thus, $\boldsymbol{\Lambda}(A)$ and $\boldsymbol{\Lambda}(B)$
are noncanonically isomorphic as ordered tuples of abstract groups.
\end{corollary}
\begin{proof}
The standard push-pull identities for a finite \'etale Galois cover \cite[Sections~1.7 and~16.1]{Fulton}
give $f_*f^*=d\operatorname{id}$ and $f^*f_*=\sum_{g\in G}g_*$ on Chow groups.
Their continuous descents give the same identities on lattices.
After inverting $d$, pullback is injective with invariant image.
Every invariant element $u$ lies in this image since $u=d^{-1}f^*f_*u$.
An isogeny over $\mathbb{C}$ is such a cover,
and its deck transformations are translations.
They lie in the connected translation group,
so Corollary~\ref{cor:connectedautomorphisms} makes every deck transformation act trivially.
Both compositions are consequently multiplication by $d$.
Torsion freeness proves injectivity and the asserted bounds.
The rational isomorphisms give equality of ranks,
and countable free abelian groups of equal rank are isomorphic.
\end{proof}

\section{Projective bundles and blow-ups}\label{sec:geometric}

The classical Chow decompositions discussed below are induced by correspondences,
and so are their inverses.
Theorem~\ref{thm:adequacy} and continuity of these operations
therefore determine their restrictions to $D^i$
and their topological descents.
We state the formulas integrally.

\Needspace{7\baselineskip}
\begin{theorem}\label{thm:bundleblowup}
Let $X$ be smooth connected projective.
\begin{enumerate}
\item Let $\mathcal{V}$ be a vector bundle of rank $e\geq1$,
and let $\pi:P=\mathbb{P}_X(\mathcal{V})\longrightarrow X$ parametrize one-dimensional quotients,
with $\xi=c_1(\mathcal{O}_P(1))$.
The map
\begin{equation*}
 \bigoplus_{a=0}^{e-1}\operatorname{CH}^{i-a}(X)_{\mathrm{Chow}}
 \longrightarrow\operatorname{CH}^i(P)_{\mathrm{Chow}},\quad
 (u_a)\longmapsto\sum_{a=0}^{e-1}\xi^a\pi^*u_a
\end{equation*}
is a topological group isomorphism.
It induces the same decompositions for $D^i$, $Q^i$, $\operatorname{CH}^i_{\mathrm{Haus}}$, and $\Lambda^i$.
In addition,
\begin{equation}\label{eq:hausdorffPB-ring}
 \operatorname{CH}^*_{\mathrm{Haus}}(P)
 \cong\operatorname{CH}^*_{\mathrm{Haus}}(X)[\xi]
 \big/\bigl(\xi^e-c_1(\mathcal{V})\xi^{e-1}+\cdots+(-1)^ec_e(\mathcal{V})\bigr)
\end{equation}
as topological graded rings.
The topology on the right is the finite coefficient topology
in the basis $1,\xi,\ldots,\xi^{e-1}$. Here $c_a(\mathcal{V})$
denotes the image of the $a$th Chern class in the Hausdorff Chow ring.
\item
Let $Z\subset X$ be smooth connected of codimension $c\geq2$,
and let $b:\widetilde{X}=\operatorname{Bl}_ZX\longrightarrow X$ be the blow-up.
Write $j:E\hookrightarrow\widetilde{X}$ and $\pi:E\longrightarrow Z$ for the exceptional divisor and its projection.
With the quotient convention of (i), $E=\mathbb{P}_Z(N_{Z/X}^{\vee})$,
where $N_{Z/X}$ is the normal bundle.
Set $\xi=c_1(\mathcal{O}_E(1))$. Then $N_{E/\widetilde{X}}=\mathcal{O}_E(-1)$.
The map
\begin{equation*}
 \begin{split}
 \operatorname{CH}^i(X)_{\mathrm{Chow}}\oplus
 \bigoplus_{a=1}^{c-1}\operatorname{CH}^{i-a}(Z)_{\mathrm{Chow}}
 &\xrightarrow{\ \sim\ }\operatorname{CH}^i(\widetilde{X})_{\mathrm{Chow}},\\
 (u,(v_a))&\longmapsto b^*u+
 j_*\sum_{a=1}^{c-1}\xi^{a-1}\pi^*v_a
 \end{split}
\end{equation*}
is a topological group isomorphism.
The same maps induce
\begin{equation}\label{eq:hausdorffblowup}
 \mathcal{B}^i(\widetilde{X})\cong
 \mathcal{B}^i(X)\oplus\bigoplus_{a=1}^{c-1}\mathcal{B}^{i-a}(Z)
\end{equation}
for $\mathcal{B}^i=D^i,Q^i,\operatorname{CH}^i_{\mathrm{Haus}}$, and $\Lambda^i$.
\end{enumerate}
The decompositions for $D^i$ and $\Lambda^i$ are isomorphisms of abstract groups.
Those for the other groups are isomorphisms of topological groups.
\end{theorem}

\begin{proof}
It is enough to check that the classical isomorphisms are compatible
with the quotient topologies and with algebraic equivalence.
Use \cite[Remark~3.2.4, Theorem~3.3 and Proposition~6.7]{Fulton},
applying the convention of lines to $\mathcal{V}^{\vee}$ in (i).
The inverse in (i) is obtained by successively pushing forward after
multiplication by powers of $\xi$ and subtracting the terms already
determined. In (ii) the base coefficient of $w$ is $b_*w$.
The coefficient of $\xi^a$ in $-j^*w$ for $1\leq a<c$ is $v_a$,
by the self-intersection formula $j^*j_*=-\xi$.
Both inverses are therefore sums of correspondence operations.
Theorems~\ref{thm:chowringcontinuous} and~\ref{thm:adequacy} make all these operations continuous
for the specified Chow quotient topologies.
Hence the classical isomorphisms are homeomorphisms,
and the projective bundle relation gives \eqref{eq:hausdorffPB-ring}
with its finite coefficient topology.

Both directions preserve algebraic equivalence and identify the closures of zero.
They therefore restrict to the algebraically trivial subgroups and to $D^i$,
and descend to topological isomorphisms on $Q^i$ and $\operatorname{CH}^i_{\mathrm{Haus}}$.
Taking fundamental groups of the finite products of $Q^i$ gives the formulas for $\Lambda^i$.
\end{proof}

\begin{corollary}\label{cor:codimtwostable}
Two smooth connected projective varieties are stably birational
if some products of them with projective spaces are birational.
The abstract group $D^2(X)$ is a stable birational invariant, noncanonically.
Consequently, closedness of rational equivalence in codimension two is a stable birational invariant.
If $X$ is stably rational, then
\[
 D^2(X)=0,\quad R^2(X)=\operatorname{CR}^2(X).
\]
More generally, all rational equivalence subgroups on $\mathbb{P}_X(\mathcal{V})$ are closed
if and only if all of them on $X$ are closed.
All rational equivalence subgroups on $\operatorname{Bl}_ZX$ are closed
if and only if all of them on both $X$ and $Z$ are closed.
\end{corollary}
\begin{proof}
Clearly $D^0=0$. In codimension one, \cite[Corollary~6.3]{HuClosures}
identifies the closure with the kernel of the Picard map on algebraically
trivial divisors. This is the group of principal divisors, so $D^1=0$.
Thus, the blow-up formula in codimension two reduces to $D^2(\operatorname{Bl}_ZX)\cong D^2(X)$.
Smooth disconnected centers can be treated one connected component at a time.
Weak factorization through smooth projective varieties \cite[Theorem~0.1.1]{AKMW}
therefore proves birational invariance.
The projective bundle formula similarly gives $D^2(X\times\mathbb{P}^a)\cong D^2(X)$ for every $a\geq0$,
proving stable birational invariance.
On projective space, all these subgroups vanish,
which proves the stably rational assertion.

For the last two equivalences, use $R^i=\operatorname{CR}^i$
if and only if $D^i=0$ and the direct sum decompositions in Theorem~\ref{thm:bundleblowup}.
Each base summand occurs.
For a blow-up, each $D^j(Z)$ occurs, for instance with $a=1$ and $i=j+1$,
so vanishing in all degrees detects both the base and the center.
\end{proof}

\begin{corollary}\label{cor:onecycleblowup}
With the notation of Theorem~\ref{thm:bundleblowup}(ii) and $\dim X\geq2$,
one has
\begin{gather*}
 Q_1(\widetilde{X})\cong Q_1(X)\times\operatorname{Alb}(Z),\quad
 \Lambda_1(\widetilde{X})\cong\Lambda_1(X)\oplus H_1(Z,\mathbb{Z})_{\mathrm{free}},
 \\
 D_1(\widetilde{X})\cong D_1(X)\oplus
 \ker\bigl(\operatorname{CH}_0(Z)^0\longrightarrow\operatorname{Alb}(Z)\bigr).
\end{gather*}
The first is a topological group isomorphism.
The maps are induced by the usual blow-up correspondences.
\end{corollary}
\begin{proof}
Set $i=\dim X-1$ in \eqref{eq:hausdorffblowup}.
The only possible exceptional summand is $a=c-1$,
which is the zero-cycle group of $Z$.
Apply \eqref{eq:zero-closure} to identify $D_0(Z)$ and \eqref{eq:classical} to identify $Q_0(Z)$ and its fundamental group.
A zero-dimensional connected center contributes zero to all displayed groups.
\end{proof}

\begin{corollary}
Let $C\subset\mathbb{P}^n$, $n\geq3$,
be a smooth connected curve of genus $g$, and let $Y=\operatorname{Bl}_C\mathbb{P}^n$.
Then
\begin{equation}\label{eq:curveblowuptuple}
 \Lambda_p(Y)\cong
 \begin{cases}
  \mathbb{Z}^{2g},&1\leq p\leq n-2,\\
  0,&p=0,n-1,n.
 \end{cases}
\end{equation}
In each fixed dimension $n\geq3$ this gives infinitely many pairwise nonisomorphic smooth rational projective varieties distinguished by $\boldsymbol{\Lambda}$.
\end{corollary}
\begin{proof}
Reindexing Theorem~\ref{thm:bundleblowup} by cycle dimension gives
\[
 \Lambda_p(Y)\cong\Lambda_p(\mathbb{P}^n)
 \oplus\bigoplus_{j=1}^{n-2}\Lambda_{p-j}(C).
\]
The projective space terms vanish,
and the only nonzero curve term is $\Lambda_0(C)=H_1(C,\mathbb{Z})$.
This proves \eqref{eq:curveblowuptuple}.
Smooth plane curves of increasing degree,
embedded in $\mathbb{P}^2\subset\mathbb{P}^n$, have unbounded genus.
Their blow-ups are rational, and distinct genera give distinct tuples,
hence nonisomorphic varieties by the isomorphism invariance recalled in Subsection~\ref{sec:lattice}.
\end{proof}

For $n=3$ this is \cite[Proposition~7.14]{HuClosures}.
The tuple is sensitive to blow-ups, but both $\mathbb{P}^2$ and a K3
surface have tuple $(0,0,0)$ and their groups $D_0$ differ.
Finally, \cite[Proposition~9.1 and Corollary~9.3]{HuClosures} gives abelian threefolds with tuples
\[
 (\mathbb{Z}^6,\mathbb{Z}^{12},\mathbb{Z}^6,0),\quad
 (\mathbb{Z}^6,\mathbb{Z}^{18},\mathbb{Z}^6,0)
\]
and constant Hodge numbers in a single smooth projective family.
Their underlying differentiable manifolds are real six-tori.
Thus, the algebraic isomorphism invariant is not an invariant
of the differentiable manifold or of smooth deformation.

\section{Regular quotients and Abel--Jacobi kernels}\label{sec:regular}
\subsection{Regular homomorphisms}

For a homomorphism $\rho:A_p(X)\longrightarrow A(\mathbb{C})$ to an abelian variety,
with $X$ smooth, regularity means that
evaluation on a cycle correspondence over a smooth pointed parameter variety is algebraic,
with refined Gysin fibers \cite[Section~3.1]{ACMV17}.
For singular $X$, we use the convention of \cite[Section~6]{HuClosures}. 
Thus, for a morphism $f:T\longrightarrow C_{p,d}(X)$ from a smooth pointed variety $(T,t_0)$,
the map
\[
 t\longmapsto\rho\bigl([f(t)-f(t_0)]\bigr)
\]
is required to be algebraic.
Signed families are treated additively.
Every cycle realization is continuous and factors through $Q_p(X)$ by \cite[Lemma~6.1]{HuClosures}.
In particular, every such $\rho$ annihilates $D_p(X)$.
\begin{corollary}\label{cor:algebraicrepresentative}
Let $X$ be smooth connected projective and $0\leq p<\dim X$.
If $s_p=\operatorname{rank}\Lambda_p(X)<\infty$,
then $A_p(X)$ admits an algebraic representative, that is, a universal regular quotient
\[
 \rho_p:A_p(X)\longrightarrow\operatorname{Ab}_p(X)(\mathbb{C}).
\]
Every surjective regular homomorphism $A_p(X)\longrightarrow A(\mathbb{C})$ satisfies $2\dim A\leq s_p$.
In particular, $2\dim\operatorname{Ab}_p(X)\leq s_p$, and $D_p(X)\subset\ker\rho_p$.
\end{corollary}
\begin{proof}
The continuity statement \cite[Lemma~6.1]{HuClosures} makes every such quotient
a quotient homomorphism of compact real Lie groups with source $Q_p(X)$.
Its target has real dimension at most $s_p$.
The existence criterion of Saito and Murre, in the form \cite[Proposition~3.2]{ACMV17},
gives the algebraic representative from this uniform dimension bound.
The last inclusion follows by applying \cite[Lemma~6.1]{HuClosures} to the universal map.
\end{proof}

\begin{corollary}\label{cor:uniquelydivisible}
Let $X$ be connected projective, $0\leq p<\dim X$,
and let $\rho:A_p(X)\twoheadrightarrow A(\mathbb{C})$ be a regular homomorphism to an abelian variety
which is injective on torsion.
Then $D_p(X)$ is uniquely divisible.
For every integer $N\geq1$, the specified homomorphism induces an isomorphism
\[
 A_p(X)[N]\xrightarrow{\ \sim\ }A(\mathbb{C})[N].
\]
In particular, these assertions hold for the canonical zero-cycle, divisor,
and codimension two quotients in \cite[Corollary~6.3]{HuClosures}.
\end{corollary}
\begin{proof}
By \cite[Theorem~6.2]{HuClosures}, $D_p(X)=\ker\rho$ and the induced map
from $Q_p(X)$ is an isomorphism. The kernel is torsion free by hypothesis.
The assertions follow from Theorem~\ref{thm:divisibility}.
\end{proof}

\begin{proposition}\label{prop:comparisoncriterion}
Let $X$ be smooth projective of dimension $n$, $0\leq p<n$ and $r=n-p$.
Suppose $s_p(X)<\infty$.
Let $\rho_p:A_p(X)\longrightarrow B$ be the algebraic representative
of Corollary~\ref{cor:algebraicrepresentative}. The homomorphism
$f:B\longrightarrow J_W^{2r-1}(X)$ determined by $f\rho_p=\psi_W$
is surjective with connected kernel, and
\[
 2\dim\ker f\leq\operatorname{rank} K_p^{\mathrm{per}}(X).
\]
Thus $\psi_W$ is an algebraic representative whenever
$\operatorname{rank}K_p^{\mathrm{per}}(X)\leq1$.
\end{proposition}
\begin{proof}
Regularity gives $f$, and surjectivity of $\psi_W$ makes $f$ surjective.
The group $\ker f=\rho_p(\ker\psi_W)$ is divisible by Suzuki's theorem
\cite[Theorem~2.3]{ACMV22}. Its finite component group is therefore trivial.
Subtracting $2\dim J_W^{2r-1}(X)$ from the dimension bound in
Corollary~\ref{cor:algebraicrepresentative} gives the inequality by
\eqref{eq:walkersplitting}. In residual rank at most one, the source
lattice has finite rank by the same splitting and the connected kernel
has dimension zero. Over $\mathbb{C}$ this makes $f$ an isomorphism.
\end{proof}

Kahn \cite[Conjecture~1]{Kahn} considers a generic abelian
threefold $P$ over a field $k_0$ finitely generated over $\mathbb{Q}$ and a
nonisotrivial elliptic curve $E$ over $k_0(t)$, where $t$ is an indeterminate.
Set $k=\overline{k_0(t)}$ and $V=P_k\times_k E_k$. He conjectures that
$A^3(V)$ has no algebraic representative. Existence is invariant under
extensions of algebraically closed fields \cite[Theorem~3.7]{ACMV17}.
For any embedding $k\hookrightarrow\mathbb{C}$, the conjecture would therefore imply
\[
 s_1(V_{\mathbb{C}})=\operatorname{rank}K_1^{\mathrm{per}}(V_{\mathbb{C}})=\aleph_0
\]
by Corollary~\ref{cor:algebraicrepresentative} and \eqref{eq:walkersplitting}.
By Proposition~\ref{prop:fourier}, the subgroup of the one-cycle lattice
fixed by inversion would then have countably infinite rank. In particular,
Walker density would fail in codimension three.

In the other direction, rational injectivity of $\Phi_{p,2p+1}$ implies
$K_p^{\mathrm{per}}(X)=0$ by \cite[Proposition~8.4]{HuClosures}.
For $p=1$ such injectivity follows from
\cite[Characterisation~15 and Theorem~16]{Peters} if
$\deg:\operatorname{CH}_0(X)_{\mathbb{Q}}\longrightarrow\mathbb{Q}$ is an isomorphism.
Furthermore,
if $n\geq4$ and $\operatorname{CH}_0(X)$ is supported on a closed subset of dimension at most three,
Suzuki \cite[Theorem~1.1]{SuzukiSmall} proves torsion bijectivity
and universality of the Walker map for $p=1$ and $p=n-3$.
Here support means surjectivity of the pushforward from the zero-cycle Chow group of that closed subset.
Applying \cite[Theorem~6.2]{HuClosures} and Corollary~\ref{cor:uniquelydivisible}
gives $Q_p(X)\cong J_W^{2r-1}(X)$ and a uniquely divisible $D_p(X)$ in these cases.

\subsection{The algebraically trivial Abel--Jacobi kernel}

For the remainder of this section,
$X$ is smooth connected projective of dimension $n$, $0\leq p<n$, and $r=n-p$.
Write $K_p^{\mathrm{AJ}}(X)=\ker\beta_a$.
Recall the quotient $\mathscr{E}_p(X)$ defined in the introduction.
The quotient homomorphism $q_p$ is open,
and its restriction to the inverse image of $\ker\overline{\beta}_a$ remains open.
Consequently,
\[
 \mathscr{E}_p(X)\cong\ker\overline{\beta}_a\subset Q_p(X)
\]
canonically as topological groups.
The decomposition in \cite[Theorem~8.2 and Corollary~8.3]{HuClosures} therefore gives
\begin{equation}\label{eq:walkeridentification}
 \mathscr{E}_p(X)\cong\mathcal{T}_p(X)\times F_p(X)
\end{equation}
noncanonically as topological groups,
with open identity component $\mathcal{T}_p(X)$.
In particular,
\begin{equation*}
 \pi_0\mathscr{E}_p(X)\cong F_p(X),\quad
 \pi_1(\mathscr{E}_p(X),0)\cong K_p^{\mathrm{per}}(X),\quad
 \pi_m(\mathscr{E}_p(X),0)=0\quad(m\geq2).
\end{equation*}
Here the map on components is the canonical one induced by $\overline{\beta}_W$,
and \eqref{eq:component-saturation} identifies its target.
\begin{corollary}
Write $t_p=\operatorname{rank}K_p^{\mathrm{per}}(X)$, permitting $t_p=\aleph_0$.
\begin{enumerate}
\item
The quotient $\mathscr{E}_p(X)$ is connected exactly
when $\overline{N}$ is saturated in $\overline{H}$.
It is discrete exactly when $t_p=0$.
It is zero exactly when both conditions hold.
\item
It is compact exactly when it is locally compact,
exactly when $t_p<\infty$.
In that case it is a finite disjoint union of $t_p$-dimensional real tori.
\item Noncanonically,
\begin{equation*}
 H_m(\mathscr{E}_p(X),\mathbb{Z})\cong
 \bigoplus_{f\in F_p(X)}\bigwedge\nolimits_{\mathbb{Z}}^mK_p^{\mathrm{per}}(X)
 \quad(m\geq0),
\end{equation*}
where $\bigwedge^0 K_p^{\mathrm{per}}=\mathbb{Z}$.
\item As an abstract group,
\begin{equation*}
 \mathscr{E}_p(X)=\ker(\operatorname{AJ}:A_p(X)\longrightarrow J_a^{2r-1}(X))/D_p(X).
\end{equation*}
Its rational dimension is zero if $t_p=0$ and is $\mathfrak{c}$ otherwise.
\end{enumerate}
\end{corollary}
\begin{proof}
The first and third assertions follow from \eqref{eq:walkeridentification}
and the exterior algebra homology of finite tori,
followed by passage to the weak union.
For the second, compact subsets of the weak torus lie in finite coordinate subtori.
If its rank is infinite, no neighborhood of zero lies in such a subtorus,
since its intersection with every further coordinate circle contains a nontrivial arc.
Hence it is not locally compact. The finite rank case is a compact torus.
For (iv), pass from cycles to rational equivalence classes.
A nonzero weak torus contains a circle as a direct summand,
and $\mathbb{T}\otimes\mathbb{Q}\cong\mathbb{R}/\mathbb{Q}$ has dimension $\mathfrak{c}$.
Its countable weak product has cardinality at most $\mathfrak{c}$.
The finite group $F_p(X)$ contributes nothing after tensoring with $\mathbb{Q}$.
\end{proof}

\begin{corollary}
For smooth $X$, let $\mathscr{E}^i(X)=\mathscr{E}_{n-i}(X)$ for $1\leq i\leq n$,
and set $\mathscr{E}^0(X)=0$.
Then $\mathscr{E}^*(X)$ is a graded ideal of $\operatorname{CH}^*_{\mathrm{Haus}}(X)$,
annihilated by $Q^*(X)$.
In particular, its square is zero.
The relation defined on cycles by algebraic triviality
together with Abel--Jacobi triviality is adequate.
\end{corollary}
\begin{proof}
The classical Abel--Jacobi map is functorial for algebraic correspondences \cite{Walker,ACMV22}.
Multiplication by a fixed Chow class is such an action, given using the diagonal,
and it preserves algebraic triviality.
Hence it preserves the indicated Abel--Jacobi kernels.
Theorem~\ref{thm:adequacy} permits passage to the Hausdorff quotient,
giving the ideal.
It lies in $Q^*(X)$, so Theorem~\ref{thm:squarezero} gives its annihilation.
Additivity, correspondence stability,
and the usual moving lemma verify adequacy,
since rational equivalence is contained in this relation.
\end{proof}

\subsection{All homologically trivial cycles}
Recall $\widetilde{\mathscr{E}}_p(X)$, $\operatorname{Griff}_p(X)$
and $\Gamma_p(X)$ from the introduction. Write
$\widetilde{K}_p^{\mathrm{AJ}}(X)$ for the kernel of the classical
Abel--Jacobi map on $\mathcal{Z}_p(X)_{\mathrm{hom}}$.
This map is continuous \cite[Proposition~3.5.12(iii)]{LF04}.
Give the Griffiths group the quotient topology and $\Gamma_p(X)$
the induced topology.
They are countable and discrete since $G_p(X)$ is open
and each of the countably many Chow varieties has finitely many components.

\begin{theorem}\label{thm:fullkernel}
There is a canonical exact sequence of topological abelian groups
\begin{equation}\label{eq:fullsequence}
 0\longrightarrow\mathscr{E}_p(X)\longrightarrow\widetilde{\mathscr{E}}_p(X)
 \longrightarrow\Gamma_p(X)_{\mathrm{disc}}\longrightarrow0,
\end{equation}
with open first subgroup. Let $\Delta_p(X)=\pi_0\widetilde{\mathscr{E}}_p(X)$.
Then $\Delta_p(X)$ is countable and fits into the canonical exact sequence
\begin{equation}\label{eq:componentext}
 0\longrightarrow F_p(X)\longrightarrow\Delta_p(X)
 \longrightarrow\Gamma_p(X)\longrightarrow0,
 \quad F_p(X)\cong\overline{N}^{\mathrm{sat}}/\overline{N}.
\end{equation}
There is a noncanonical isomorphism of topological groups
\begin{equation}\label{eq:fullspacedecomp}
 \widetilde{\mathscr{E}}_p(X)\cong
 \mathcal{T}_p(X)\times\Delta_p(X)_{\mathrm{disc}}.
\end{equation}
Consequently its based fundamental group is $K_p^{\mathrm{per}}(X)$
and its higher homotopy groups vanish.
\end{theorem}
\begin{proof}
The intersection of $\widetilde{K}_p^{\mathrm{AJ}}(X)$
with $G_p(X)$ is $K_p^{\mathrm{AJ}}(X)$ and is open.
Its image modulo $\operatorname{CR}_p(X)$ is therefore the open subgroup $\mathscr{E}_p(X)$.
Projection to the Griffiths group has image exactly $\Gamma_p(X)$.
Indeed, if $[z]\in\Gamma_p(X)$, then $\operatorname{AJ}(z)\in J_a^{2r-1}(X)$.
Choose $g\in G_p(X)$ with the same Abel--Jacobi value.
The cycle $z-g$ belongs to $\widetilde{K}_p^{\mathrm{AJ}}(X)$ and represents $[z]$.
The kernel of this projection is $K_p^{\mathrm{AJ}}(X)$.
The projection onto $\Gamma_p(X)_{\mathrm{disc}}$ is continuous and open because its kernel is open.
Quotienting by $\operatorname{CR}_p(X)$ gives \eqref{eq:fullsequence} with the stated topologies.

The identity component of the open subgroup $\mathscr{E}_p(X)$ is $\mathcal{T}_p(X)$,
and its components are open. 
Thus, this is also the open identity component of $\widetilde{\mathscr{E}}_p(X)$.
Taking component groups gives \eqref{eq:componentext}, including countability.
The divisible group $\mathcal{T}_p(X)$ is injective by \cite[Tag 01D7]{Stacks}.
The exact sequence
\[
 0\longrightarrow\mathcal{T}_p(X)\longrightarrow\widetilde{\mathscr{E}}_p(X)
 \longrightarrow\Delta_p(X)\longrightarrow0
\]
therefore splits as a sequence of abelian groups.
A section from the discrete group $\Delta_p(X)$ is continuous.
The induced group isomorphism is a homeomorphism on each open component,
proving \eqref{eq:fullspacedecomp}.
This splitting does not require a section of \eqref{eq:componentext}.
The homotopy assertions follow from the weak torus identity component.
\end{proof}

For $n\geq4$ the torsion subgroup of $\Gamma_1(X)$ is the group
$T_1(X)$ considered in \cite[Section~4]{Ma}. If, in addition, $\operatorname{CH}_0(X)$
is supported in dimension at most two, \cite[Theorem~4.1]{Ma} gives
$T_1(X)=\operatorname{Griff}_1(X)$, while \cite[Theorem~1.1]{SuzukiSmall}
and \cite[Theorem~6.2]{HuClosures} give $\mathcal{T}_1(X)=0$.
In this case $\widetilde{\mathscr{E}}_1(X)$ is a discrete extension
of the full Griffiths group by $F_1(X)$. In fact, if $K$ denotes
the kernel of the Abel--Jacobi map on homologically trivial one-cycle
Chow classes, then the natural map $K_{\mathrm{tors}}\longrightarrow\Delta_1(X)$ is
an isomorphism. Indeed, $\Delta_1(X)=K/D_1(X)$ is torsion by the extension,
and $D_1(X)$ is uniquely divisible by Corollary~\ref{cor:uniquelydivisible}.
Every class killed by $N$ in this quotient therefore has a unique lift
in $K[N]$.

\subsection{Actions of birational correspondences}

We use the dimension convention for birational correspondences.
If $\dim X=m$ and $\dim Y=n$, a class in
$\operatorname{CH}_m(X\times Y)$ has degree $n-m$ in the convention of
Section~\ref{sec:intersection}. It preserves cycle dimension, and its
transpose preserves codimension. The kernel quotients are zero outside
the range specified in the introduction.

\begin{theorem}\label{thm:AJstablebirational}
Let $X,Y$ be smooth connected projective varieties.
For $\gamma\in\operatorname{CH}_m(X\times Y)$ the maps
\[
 \begin{aligned}
 \gamma_* &: \mathscr{E}_1(X)\longrightarrow\mathscr{E}_1(Y),&
 \gamma_* &: \widetilde{\mathscr{E}}_1(X)\longrightarrow\widetilde{\mathscr{E}}_1(Y),\\
 ({}^t\gamma)_* &: \mathscr{E}^3(Y)\longrightarrow\mathscr{E}^3(X),&
 ({}^t\gamma)_* &: D^2(Y)\longrightarrow D^2(X)
 \end{aligned}
\]
depend only on the restriction of $\gamma$ to
$\operatorname{CH}_0(Y_{\mathbb{C}(X)})$. Here the last map is taken
on abstract groups. All four groups are stable birational invariants,
as are the component groups and fundamental groups of the three
topological groups.
\end{theorem}
\begin{proof}
By correspondence functoriality of the classical Abel--Jacobi map
\cite[Introduction]{ACMV22} and Theorem~\ref{thm:adequacy}, these
actions are defined on Chow classes and preserve the relevant kernels.
A quotient homomorphism of topological groups restricts to an open
surjection over every subgroup of its target. Hence the quotients of
the Abel--Jacobi kernels on cycles by $\operatorname{CR}$ carry the same
topologies as the corresponding subgroups of the Hausdorff Chow groups.
This gives continuity and compatibility with composition.

By \cite[Lemma~2.3.7 and the proof of Theorem~2.4.2]{KS} and additivity,
it suffices to consider one summand $(u\times\operatorname{id}_Y)_*\delta$ with
$u:Z\longrightarrow X$ proper, $Z$ smooth projective of dimension $m-c$,
$c\geq1$, and $\delta\in\operatorname{CH}_m(Z\times Y)$.
Over $\mathbb{C}$ these factorizations are integral, using resolutions
of the images in $X$ of the components of a representative supported
over a proper closed subset.
The projection formula factors the first two actions through $u^*$,
hence through $\mathscr{E}_{1-c}(Z)$ and
$\widetilde{\mathscr{E}}_{1-c}(Z)$. They vanish by \eqref{eq:zero-closure}
for $c=1$ and by dimension for $c>1$.
The transposed actions factor through $({}^t\delta)_*$, with intermediate
groups $\mathscr{E}^{3-c}(Z)$ and $D^{2-c}(Z)$. Both vanish by
\eqref{eq:classical} and the vanishing of $D^1$ and $D^0$.
This proves the factorization. Birational maps and projections from
products with projective spaces become invertible in this category
\cite[Proposition~2.3.8(b),(c)]{KS}, proving the asserted invariance.
\end{proof}

In particular the component sequence \eqref{eq:componentext} for
one-cycles is preserved by these isomorphisms. The invariance of the
finite kernels in cycle dimension one and codimension three was proved
in \cite[Lemma~4.1]{SuzukiSmall}. The transposed argument uses only
the algebraically trivial kernel in codimension two.

\section{Walker density, residual lattices, and Lefschetz maps}\label{sec:walkerdensity}

Throughout this section, $X$ is smooth connected projective of dimension $n$, $0\leq p<n$,
and $r=n-p$.

\subsection{Walker density and torsion of prescribed order}
Write $A_p^W(X)=\ker\psi_W\subset A_p(X)$.

The structural decomposition \eqref{eq:walkersplitting}
gives the canonical exact sequence of abstract groups
\begin{equation}\label{eq:walkerdensityexact}
 0\longrightarrow D_p(X)\longrightarrow A_p^W(X)
 \longrightarrow\mathcal{T}_p(X)\longrightarrow0.
\end{equation}
By \eqref{eq:walkersplitting}, Walker density is equivalent to each of
$\mathcal{T}_p(X)=0$, $K_p^{\mathrm{per}}(X)=0$ and $D_p(X)=A_p^W(X)$.
In this case \eqref{eq:walkeridentification} and \eqref{eq:fullspacedecomp} give
$\mathscr{E}_p(X)\cong F_p(X)$ and
$\widetilde{\mathscr{E}}_p(X)\cong\Delta_p(X)_{\mathrm{disc}}$.

\begin{proposition}\label{prop:fixedwalker}
For every integer $N\geq2$ there is a canonical isomorphism
\[
 \frac{A_p^W(X)[N]}{D_p(X)[N]}
 \cong\frac{K_p^{\mathrm{per}}(X)}{NK_p^{\mathrm{per}}(X)}.
\]
In particular, Walker density is equivalent to $A_p^W(X)[2]=D_p(X)[2]$.
Any one integer $N\geq2$ may replace $2$ in this criterion.
\end{proposition}
\begin{proof}
By Theorem~\ref{thm:divisibility}, applying $N$-torsion to
\eqref{eq:walkerdensityexact} preserves exactness. Apply \eqref{eq:torusN}
to $\mathcal{T}_p(X)$ and use the freeness of $K_p^{\mathrm{per}}(X)$.
\end{proof}

By \cite[Theorem~8.9(ii)]{HuClosures}, if
\begin{equation}\label{eq:oneprimehypothesis}
 \psi_W:A_p(X)[\ell]\longrightarrow J_W^{2r-1}(X)[\ell]
\end{equation}
is injective for some prime $\ell$,
then $K_p^{\mathrm{per}}(X)=0$.

The sufficient hypothesis \eqref{eq:oneprimehypothesis} is not asserted for all varieties.
Suzuki \cite[Remark~1.2]{SuzukiSmall}, referring to Schoen's construction, recalls a smooth fourfold
whose algebraically trivial codimension three Chow group has infinitely many elements killed by a fixed prime.
Its Walker target has only finitely many such torsion points,
so injectivity fails at that prime.
This example leaves open whether the torsion kernel lies in $D_p(X)$.
By \eqref{eq:classical} and \eqref{eq:walkerperiod}, Walker density holds
for zero-cycles, divisors and cycles of codimension two, hence in every
degree for $n\leq3$.

\subsection{The second correspondence filtration step}
Let $F_B^\nu\operatorname{CH}^r(X)_{\mathbb{Q}}$
be Saito's decreasing correspondence filtration in the form given in \cite[Definition~2.4]{LewisSaito}.
We use that definition with rational coefficients and do not assume its conjectural separation.
Algebraic correspondences preserve the filtration index,
and $F_B^1$ is the homologically trivial subgroup.
The comparison needed here is the established identity
\begin{equation}\label{eq:knownsaitoAJ}
 F_B^2\operatorname{CH}^r(X)_{\mathbb{Q}}\cap A^r(X)_{\mathbb{Q}}
 =\ker\left(\operatorname{AJ}_{\mathbb{Q}}\big|_{A^r(X)_{\mathbb{Q}}}\right),
\end{equation}
of Saito \cite[Section~4]{Saito}, recalled in \cite[Proposition~2.5]{LewisSaito}.
Here $\operatorname{AJ}_{\mathbb{Q}}$ takes values
in the abstract group $J^{2r-1}(X)(\mathbb{C})\otimes\mathbb{Q}$.

\begin{proposition}\label{prop:filtrationcomparison}
There is a canonical exact sequence of rational vector spaces
\begin{equation}\label{eq:BBresidual}
 0\longrightarrow D^r(X)_{\mathbb{Q}}
 \longrightarrow F_B^2\operatorname{CH}^r(X)_{\mathbb{Q}}\cap A^r(X)_{\mathbb{Q}}
 \longrightarrow\mathcal{T}_{n-r}(X)\otimes\mathbb{Q}
 \longrightarrow0.
\end{equation}
Consequently, Walker density for $(X,n-r)$ is equivalent to
\begin{equation}\label{eq:BBdensity}
 D^r(X)_{\mathbb{Q}}
 =F_B^2\operatorname{CH}^r(X)_{\mathbb{Q}}\cap A^r(X)_{\mathbb{Q}}.
\end{equation}
The induced filtration
\[
 F_D^\nu D^r(X)_{\mathbb{Q}}
 :=D^r(X)_{\mathbb{Q}}\cap F_B^\nu\operatorname{CH}^r(X)_{\mathbb{Q}}
\]
satisfies $F_D^0=F_D^1=F_D^2=D^r(X)_{\mathbb{Q}}$, without assuming Walker density.
\end{proposition}
\begin{proof}
Continuity of the Abel--Jacobi map implies that it annihilates $D^r(X)$,
so \eqref{eq:knownsaitoAJ} gives the asserted inclusion.
Since $\alpha$ is an isogeny,
tensoring it with $\mathbb{Q}$ gives an isomorphism of abstract rationalized groups.
Hence the middle term of \eqref{eq:BBresidual} is $A_{n-r}^W(X)\otimes\mathbb{Q}$.
Tensor \eqref{eq:walkerdensityexact} with $\mathbb{Q}$ to obtain the exact sequence.
A nonzero weak torus contains a circle as a direct summand, and
\[
 (\mathbb{R}/\mathbb{Z})\otimes\mathbb{Q}\cong\mathbb{R}/\mathbb{Q}\neq0.
\]
Thus, the final term vanishes exactly when $\mathcal{T}_{n-r}(X)=0$,
proving \eqref{eq:BBdensity}.
Decreasingness and the inclusion in the second step prove the assertion about $F_D$.
\end{proof}

For zero-cycles, every degree zero class is algebraically trivial
and the Abel--Jacobi map is the Albanese map.
Therefore \eqref{eq:zero-closure} and \eqref{eq:knownsaitoAJ}
give $D_0(X)_{\mathbb{Q}}=F_B^2\operatorname{CH}_0(X)_{\mathbb{Q}}$.

Both directions in Theorem~\ref{thm:bundleblowup} are induced by correspondences.
They preserve $F_B^\nu$ and $D^r$, hence also $F_D^\nu$.
For example,
\begin{equation*}
 F_D^\nu D^r(\operatorname{Bl}_ZX)_{\mathbb{Q}}
 \cong F_D^\nu D^r(X)_{\mathbb{Q}}
 \oplus\bigoplus_{a=1}^{c-1}F_D^\nu D^{r-a}(Z)_{\mathbb{Q}}.
\end{equation*}
The filtration index is unchanged.
In particular, the stable birational invariance of $D^2(X)_{\mathbb{Q}}$
in Corollary~\ref{cor:codimtwostable} respects this filtration.

\subsection{Functoriality and geometric decompositions of the residual lattice}
Define the integral period homomorphism
\begin{equation}\label{eq:epsilonperiod}
 \varepsilon_p=\iota_{W,p}\rho_{W,p}:
 \Lambda_p(X)\longrightarrow H_{2p+1}(X,\mathbb{Z})_{\mathrm{free}}.
\end{equation}
Its kernel is $K_p^{\mathrm{per}}(X)$.
Extend $\varepsilon_p$ by zero outside $0\leq p<n$.
Poincar\'e duality identifies \eqref{eq:epsilonperiod} with
\[
 \varepsilon^r:\Lambda^r(X)\longrightarrow
 H^{2r-1}(X,\mathbb{Z})_{\mathrm{free}},
\]
with the Tate normalization of Section~\ref{sec:preliminaries}.
It is induced on fundamental groups by the map to the full intermediate Jacobian.

\begin{theorem}\label{thm:residualgeometry}
The groups $K^{\mathrm{per},r}$ form a subfunctor of the lattice functor indexed by codimension
for algebraic correspondences.
Let $\mathcal{V}$ have rank $e\geq1$ on a smooth projective $X$,
and let $Z\subset X$ be smooth connected of codimension $c\geq2$.
The standard geometric correspondences induce integral isomorphisms
\begin{align}
 K^{\mathrm{per},r}(\mathbb{P}_X(\mathcal{V}))
 &\cong\bigoplus_{a=0}^{e-1}K^{\mathrm{per},r-a}(X),\label{eq:residualPB}\\
 K^{\mathrm{per},r}(\operatorname{Bl}_ZX)
 &\cong K^{\mathrm{per},r}(X)
 \oplus\bigoplus_{a=1}^{c-1}K^{\mathrm{per},r-a}(Z).\label{eq:residualblowup}
\end{align}
For a surjective morphism $f:Y\longrightarrow X$ of smooth connected projective varieties,
let $f_{K,p}$ and $\tau_{K,p}$ denote the restrictions to the residual
lattices of the pushforward and transfer of Proposition~\ref{prop:descent}. Then
\begin{equation}\label{eq:residualtransfer}
 f_{K,p}\tau_{K,p}=d\operatorname{id}_{K_p^{\mathrm{per}}(X)}.
\end{equation}
In particular, $K_p^{\mathrm{per}}(Y)=0$ implies $K_p^{\mathrm{per}}(X)=0$.
\end{theorem}
\begin{proof}
Let $\Gamma\in\operatorname{CH}^{\dim X+s}(X\times Y)$,
and write $\Gamma_H$ for its cohomological action modulo torsion.
Naturality of the classical Abel--Jacobi map for correspondences \cite[Introduction]{ACMV22} gives
\begin{equation}\label{eq:residualnaturality}
 \varepsilon_Y^{r+s}\circ\Gamma_{\Lambda}
 =\Gamma_H\circ\varepsilon_X^r:
 \Lambda^r(X)\longrightarrow H^{2r+2s-1}(Y,\mathbb{Z})_{\mathrm{free}}.
\end{equation}
Indeed, $\varepsilon^r$ is the map on fundamental groups
of the classical Abel--Jacobi realization through $Q^r$.
Thus $\Gamma_{\Lambda}$ preserves its kernel. By
Theorem~\ref{thm:algebraiccorrespondences} this action factors through algebraic equivalence.

The classical projective bundle and blow-up decompositions of odd cohomology
are induced by the same forward and inverse correspondences
as the Chow decompositions \cite[Theorem~3.3, Proposition~6.7, and Chapter~19]{Fulton}.
They remain direct sum decompositions after quotienting by torsion.
 Combining them with Theorem~\ref{thm:bundleblowup} and \eqref{eq:residualnaturality}
 identifies each period map with the direct sum of the component period maps.
 Taking kernels proves \eqref{eq:residualPB} and \eqref{eq:residualblowup}.

Both maps in Proposition~\ref{prop:descent} are correspondence operations,
so they preserve period kernels.
Restricting \eqref{eq:latticetransfer} proves \eqref{eq:residualtransfer}.
If the residual group on $Y$ is zero, this identity kills the group on $X$ by $d$.
It is a subgroup of a free abelian group, hence torsion free and therefore zero.
\end{proof}

\begin{corollary}
The abstract group $K^{\mathrm{per},3}(X)$ is a stable birational invariant of smooth connected projective varieties.
Walker density holds in all cycle dimensions for $\mathbb{P}_X(\mathcal{V})$
if and only if it does for $X$. It holds in all cycle dimensions for $\operatorname{Bl}_ZX$
if and only if it does for both $X$ and $Z$.
Its validity descends along surjective morphisms of smooth projective varieties
and is invariant under isogenies of complex abelian varieties.
\end{corollary}
\begin{proof}
The first assertion follows by taking fundamental groups in
Theorem~\ref{thm:AJstablebirational}.
The two equivalences follow from the decompositions since every base term
occurs and each center term occurs with $a=1$.
Descent is Theorem~\ref{thm:residualgeometry}.
Finally, the two isogeny compositions in Corollary~\ref{cor:galoisisogeny} restrict to multiplication
by the degree on residual lattices.
Thus, their rationalizations are isomorphisms, and torsion freeness proves invariance of vanishing.
\end{proof}

For smooth stably rational varieties of dimension at most five,
Walker density follows in all degrees. Besides the classical cases, only
codimension three and cycle dimension one occur, both covered by
Theorem~\ref{thm:AJstablebirational}. More generally,
\cite[Theorem~1.1]{SuzukiSmall} and \cite[Theorem~6.2]{HuClosures}
give the conclusion for $p=1,n-3$
when $n\geq4$ and $\operatorname{CH}_0(X)$ is supported on a subset of dimension at most three.

\subsection{One-cycles on abelian varieties}

For an abelian variety $P$, write $[m]:P\longrightarrow P$ for
multiplication by an integer $m$ and set $U_m=[m]_*$
on $\Lambda_1(P)$. The following test uses only lattice endomorphisms.

\begin{proposition}\label{prop:fourier}
Let $P$ have dimension $g\geq4$. 
For $m\geq2$ set $B_{g,m}(u)=\prod_{j=4}^g(u-m^j)$. 
Then
\[
 K_1^{\mathrm{per}}(P)=\ker\bigl(B_{g,m}(U_m):\Lambda_1(P)\longrightarrow\Lambda_1(P)\bigr).
\]
If $g=4$, one also has
\[
 K_1^{\mathrm{per}}(P)=\ker(U_{-1}-\operatorname{id}).
\]
Thus Walker density for one-cycles on an abelian fourfold holds exactly
when inversion acts by $-\operatorname{id}$ on $\Lambda_1(P)$.
\end{proposition}
\begin{proof}
Let $\widehat{P}$ be the dual abelian variety and let $\mathcal{P}$ be the
normalized Poincar\'e line bundle on $P\times\widehat{P}$.
The rational Fourier correspondence
$\mathcal{F}=\sum_{j=0}^{2g}\mathcal{F}_j$ with
$\mathcal{F}_j=c_1(\mathcal{P})^j/j!$ satisfies
$\left({}^t\mathcal{F}\right)\circ\mathcal{F}=(-1)^g\Gamma_{[-1]}$, where
$\Gamma_{[-1]}$ is the graph of inversion
\cite[proof of Theorem~4.5, over a point with rational coefficients]{Fourier}.
It follows from Theorem~\ref{thm:residualgeometry} that its action
on the direct sum of the rational residual lattices is injective.

On $K_1^{\mathrm{per}}(P)_{\mathbb{Q}}$ the $j$th term takes values in
$K^{\mathrm{per},j-1}(\widehat{P})_{\mathbb{Q}}$. By \eqref{eq:classical}
and the range convention this is zero unless $4\leq j\leq g$.
The identity $([m]\times\operatorname{id})^*\mathcal{P}\cong
\mathcal{P}^{\otimes m}$ and the projection formula give
$(\mathcal{F}_j)_*U_m=m^j(\mathcal{F}_j)_*$.
Consequently $B_{g,m}(U_m)$ kills the rational residual lattice,
and hence the integral one by torsion freeness. Conversely, $U_m$ acts
on $H_3(P,\mathbb{Z})$ by $m^3$, and $B_{g,m}(m^3)\neq0$.
Applying the period map \eqref{eq:epsilonperiod} proves the reverse inclusion.

For $g=4$ the same argument applies to $m=-1$, since only $j=4$
occurs and $(-1)^3\neq(-1)^4$. If the fixed subgroup is zero, then
$(U_{-1}+\operatorname{id})\Lambda_1(P)=0$ because $U_{-1}^2=\operatorname{id}$.
The converse follows from torsion freeness.
\end{proof}

\subsection{Lefschetz maps and rank bounds}
Here an isogeny of real tori means a continuous surjective homomorphism with finite kernel.
Let $X$ be smooth connected projective of dimension $n\geq1$,
and let $h$ be the first Chern class of an ample line bundle.
Multiplication by $h$ induces continuous homomorphisms
\[
 L_h:Q_p(X)\longrightarrow Q_{p-1}(X)
\]
and homomorphisms of their fundamental groups,
by Theorem~\ref{thm:chowringcontinuous}.
We use $L_h$ also for the compatible cap product operator on homology.
Define
\begin{equation*}
 \begin{split}
 V_p(X)&=\operatorname{im}\left(\Phi_{p,2p+1}\otimes\mathbb{Q}\right)
 \subset H_{2p+1}(X,\mathbb{Q}),\\
 v_p(X)&=\dim_{\mathbb{Q}}V_p(X)=2\dim J_W^{2n-2p-1}(X),\quad
 t_p(X)=\operatorname{rank}K_p^{\mathrm{per}}(X).
 \end{split}
\end{equation*}
The Walker comparison \cite[Equation~(8.7)]{HuClosures} gives
\begin{equation}\label{eq:rankdecomposition}
 s_p(X)=v_p(X)+t_p(X).
\end{equation}
Here $v_p$ is finite and even. If $t_p$ is countably infinite, the equality uses cardinal addition.

The classical Picard--Albanese Lefschetz isogeny is
\begin{equation}\label{eq:picardalbaneseL}
 \phi_h=L_h^{n-1}:Q_{n-1}(X)=\operatorname{Pic}^0(X)
 \longrightarrow Q_0(X)=\operatorname{Alb}(X).
\end{equation}
For a very ample class this is recalled in \cite[Section~2.3.1]{Vial}.
For an ample $h$, take a very ample multiple $mh$ and use
$\phi_{mh}=[m^{n-1}]\circ\phi_h$, where brackets denote multiplication.
Its lattice map is $h^{n-1}:H^1(X,\mathbb{Z})\longrightarrow H^{2n-1}(X,\mathbb{Z})_{\mathrm{free}}$,
an injection with finite cokernel.

\begin{theorem}\label{thm:lefschetzbounds}
Let $0\leq p<n$, and suppose that $2p+1\geq n$ and $K_p^{\mathrm{per}}(X)=0$.
For every integer $0\leq a\leq2p+1-n$, the homomorphism
\begin{equation}\label{eq:lefschetzlatticeinjection}
 L_h^a:\Lambda_p(X)\longrightarrow\Lambda_{p-a}(X)
\end{equation}
is injective, and the corresponding map on $Q$ has finite kernel.
Without any conjectural assumption,
\begin{gather}
 s_0(X)=s_{n-1}(X)=b_1(X),\quad
 s_j(X)\geq b_1(X)\quad(0\leq j<n),\label{eq:albanesebound}\\
 s_j(X)\geq s_{n-2}(X)=2\dim J_a^3(X)\geq b_1(X)
 \quad(1\leq j\leq n-2,\ n\geq3).\label{eq:codimtwobound}
\end{gather}
For every $0\leq j<n$,
the map $L_h^j:Q_j(X)\longrightarrow Q_0(X)$ is surjective,
its lattice map has finite cokernel,
and $H^1(X,\mathbb{Q})$ is a direct summand of $\Lambda_j(X)_{\mathbb{Q}}$
through the indicated Lefschetz maps.
\end{theorem}
\begin{proof}
Let $e=2p+1-n$.
Hard Lefschetz makes $L_h^e$ an isomorphism
from $H_{2p+1}(X,\mathbb{Q})$ to $H_{2n-2p-1}(X,\mathbb{Q})$.
Since $L_h^e=L_h^{e-a}L_h^a$, each $L_h^a$ with $0\leq a\leq e$ is injective.
By the naturality of \eqref{eq:epsilonperiod},
a class killed by \eqref{eq:lefschetzlatticeinjection} has zero rational period.
The hypothesis makes $\varepsilon_p$ injective, and $\Lambda_p$ is torsion free,
so that class is zero.
The source $Q_p$ is the finite-dimensional Walker torus.
Its compact image lies in a finite coordinate torus of the target.
Injectivity on lattices makes the kernel of this finite-dimensional torus homomorphism zero-dimensional,
hence finite.

Apply this conclusion first to $p=n-1$,
where $K_{n-1}^{\mathrm{per}}=0$, to obtain \eqref{eq:albanesebound}.
Applying it to $p=n-2$ gives \eqref{eq:codimtwobound}, since
$K_{n-2}^{\mathrm{per}}=0$ by the classical codimension two comparison.
Both endpoint equalities and the expression involving $J_a^3$ follow from \eqref{eq:classical}.

For the last assertions, write $a_j=L_h^{n-1-j}:Q_{n-1}\longrightarrow Q_j$
and $b_j=L_h^j:Q_j\longrightarrow Q_0$.
Then $b_ja_j=\phi_h$. The isogeny \eqref{eq:picardalbaneseL} makes $b_j$ surjective.
Its lattice image contains the finite index image of $\phi_{h,*}$,
so its cokernel is finite.
Finally,
\[
 (\phi_{h,*}\otimes\mathbb{Q})^{-1}(b_{j,*}\otimes\mathbb{Q})
\]
is a left inverse to $a_{j,*}\otimes\mathbb{Q}$,
proving the rational direct summand statement.
No integral splitting of \eqref{eq:lefschetzlatticeinjection} is asserted.
\end{proof}

In particular, $Q_j(X)=0$ for any $j<n$ implies $\operatorname{Alb}(X)=0$.
For $n\geq2$ we also have $s_{n-2}(X)\leq2h^{2,1}(X)$,
since its period Hodge structure has only types $(2,1)$ and $(1,2)$.

\subsection{Conditional duality and the integral obstruction}
For $2p+1\geq n$, set $e=2p+1-n$. The complementary map is
\begin{equation}\label{eq:correctLefschetz}
 L_h^e:Q_p(X)\longrightarrow Q_q(X),\quad q=n-p-1.
\end{equation}

Hard Lefschetz and compatibility with cycle maps always give
\begin{equation}\label{eq:periodinequality}
 L_h^eV_p(X)\subseteq V_q(X),\quad v_p(X)\leq v_q(X).
\end{equation}
For $e>0$, equality follows if the intersection pairing
\[
 V_p(X)\times V_q(X)\longrightarrow\mathbb{Q}
\]
is nondegenerate, by \cite[Lemma~2.2]{Vial}.
The comparison between the rational coniveau subspaces of
\cite[Proposition~2.8]{Walker} and the spaces generated by curve
correspondences is recalled in \cite[p.~795]{Vial}.
The Lefschetz standard conjecture $B(X)$
implies this nondegeneracy \cite[Lemma~2.1]{Vial}.
When $e=0$, one has $p=q$ and the comparison is the identity.
Replacing an ample class by a positive very ample multiple in these
results leaves the rational comparison unchanged.

\begin{proposition}\label{prop:conditionalduality}
Let $0\leq p<n$, $q=n-p-1$, and $e=2p+1-n\geq0$. If
\[
 K_p^{\mathrm{per}}(X)=K_q^{\mathrm{per}}(X)=0,
 \quad L_h^eV_p(X)=V_q(X),
\]
then \eqref{eq:correctLefschetz} is an isogeny of the finite-dimensional quotient tori.
In particular, it induces an isomorphism of rational lattices,
and $Q_p(X)\cong Q_q(X)$ noncanonically as topological groups.
If Walker density holds for $X$ in every degree and $B(X)$ holds,
then
\begin{equation}\label{eq:symmetricunimodal}
 s_p(X)=s_{n-p-1}(X),\quad
 s_0(X)\leq s_1(X)\leq\cdots\leq s_{\lfloor(n-1)/2\rfloor}(X).
\end{equation}
All these ranks are finite and even.
The isogeny in the first assertion is an isomorphism
if and only if its specified integral lattice map has zero cokernel.
\end{proposition}
\begin{proof}
The vanishing hypotheses identify both quotient tori with their Walker factors.
The equality of period spaces makes the induced lattice map a rational isomorphism,
hence an integral injection with finite cokernel.
The associated torus homomorphism is therefore an isogeny,
with kernel isomorphic to that cokernel.
This also proves the last assertion.

Under the two global hypotheses, \eqref{eq:periodinequality} is an equality on complementary degrees,
so \eqref{eq:rankdecomposition} gives symmetry and finite even ranks.
On the high degree side, $L_h:H_{2p+1}(X,\mathbb{Q})\longrightarrow H_{2p-1}(X,\mathbb{Q})$ is injective
whenever $2p+1>n$ and sends $V_p$ into $V_{p-1}$.
Hence $v_p\leq v_{p-1}$ on that side.
Symmetry gives the increasing inequalities in \eqref{eq:symmetricunimodal}.
\end{proof}

Even the endpoint isogeny need not be an isomorphism.
Let $E$ be an elliptic curve, $X=E\times\mathbb{P}^1$,
and
\[
 H=\operatorname{pr}_E^*M\otimes\operatorname{pr}_{\mathbb{P}^1}^*\mathcal{O}_{\mathbb{P}^1}(2),
 \quad \deg M\geq3.
\]
This line bundle is very ample.
With $h=c_1(H)$, the homomorphism $L_h:Q_1(X)\longrightarrow Q_0(X)$ identifies with $[2]:E\longrightarrow E$.
Indeed, for a degree zero divisor $D$ on $E$,
its intersection is $\operatorname{pr}_E^*D\cdot h=2D\times[\mathrm{pt}]$.
Its kernel is $(\mathbb{Z}/2\mathbb{Z})^2$.

When $n\leq3$, every complementary pair
consists either of the Picard--Albanese endpoints or of a single middle group.
Hence $Q_p(X)\cong Q_{n-p-1}(X)$ as topological groups in this range.
For a fourfold, $s_2=v_2$ and $s_1\geq s_2$ by \eqref{eq:codimtwobound}.
If $B(X)$ holds, then $v_1=v_2$ and
\[
 Q_1(X)\cong Q_2(X)
 \quad\Longleftrightarrow\quad K_1^{\mathrm{per}}(X)=0.
\]

\section{Rational varieties and restriction obstructions}
\subsection{One-cycles on smooth stably rational varieties}

A variety $X$ is stably rational if $X\times\mathbb{P}^a$ is rational for some integer $a\geq0$.
\begin{theorem}\label{thm:stablyrationalclosure}
Let $X$ be a smooth connected stably rational projective variety of dimension $n\geq2$.
Then the classical Abel--Jacobi map on $G_1(X)$ induces a topological group isomorphism
\begin{equation}\label{eq:stablerationalquotient}
 Q_1(X)\xrightarrow{\ \sim\ }J^{2n-3}(X),\quad
 \Lambda_1(X)\cong H_3(X,\mathbb{Z})_{\mathrm{free}},\quad
 \operatorname{CR}_1(X)=\ker\bigl(\operatorname{AJ}|_{G_1(X)}\bigr).
\end{equation}
The displayed intermediate Jacobian is an abelian variety and is an algebraic representative for $A_1(X)$.
The kernel $D_1(X)$ is uniquely divisible. Moreover, $\operatorname{Griff}_1(X)=0$
and $\widetilde{\mathscr{E}}_1(X)=0$.
The closure homotopy groups are
\begin{equation*}
 \pi_1\operatorname{CR}_1(X)\cong H_3(X,\mathbb{Z})_{\mathrm{tors}},\quad
 \pi_m\operatorname{CR}_1(X)\cong H_{m+2}(X,\mathbb{Z})\quad(m\geq2).
\end{equation*}
In particular, every homotopy group of the closure is finitely generated and its fundamental group is finite.
Noncanonically,
\begin{equation}\label{eq:stablerationaltype}
 \operatorname{CR}_1(X)\simeq
 K\bigl(H_3(X,\mathbb{Z})_{\mathrm{tors}},1\bigr)
 \times\prod_{m=2}^{2n-2}K\bigl(H_{m+2}(X,\mathbb{Z}),m\bigr).
\end{equation}
There are also a noncanonical topological group isomorphism
and a homotopy equivalence
\begin{equation}\label{eq:stablerationalchow}
 \operatorname{CH}^{\mathrm{Haus}}_1(X)
 \cong J^{2n-3}(X)\times H_2(X,\mathbb{Z})_{\mathrm{disc}},\quad
 \operatorname{CH}_1(X)_{\mathrm{Chow}}\simeq
 J^{2n-3}(X)\times H_2(X,\mathbb{Z})_{\mathrm{disc}}.
\end{equation}
\end{theorem}
\begin{proof}
We use the integral comparison for smooth rational projective varieties
\cite[p.~2537, corollary following Theorem~1.23]{Nie}.
Choose $a\geq0$ such that $X\times\mathbb{P}^a$ is rational.
Projection and the section at a point of $\mathbb{P}^a$ are proper.
By naturality for proper pushforward, the cycle map of $X$ is a retract
of the cycle map of $X\times\mathbb{P}^a$. Hence
\begin{equation}\label{eq:stablerationalcomparison}
 \Phi_{1,k}:L_1H_k(X)\xrightarrow{\ \sim\ }H_k(X,\mathbb{Z})
 \quad(k\geq2).
\end{equation}
In degree two this also gives $\operatorname{Griff}_1(X)=0$.

By \cite[Proposition~8.4]{HuClosures}, the case $k=3$ gives
$K_1^{\mathrm{per}}(X)=0$. Apply Proposition~\ref{prop:comparisoncriterion}.
Integral surjectivity in degree three and \eqref{eq:walkerperiod}
identify the Walker lattice with all of $H_3(X,\mathbb{Z})_{\mathrm{free}}$.
Hence the Walker isogeny onto the classical algebraic Jacobian is an isomorphism,
and that algebraic Jacobian is the full $J^{2n-3}(X)$.
This proves \eqref{eq:stablerationalquotient} and its universal property.
The exact sequence \eqref{eq:exact} and \eqref{eq:stablerationalcomparison}
identify $\pi_1\operatorname{CR}_1(X)$ with $H_3(X,\mathbb{Z})_{\mathrm{tors}}$.
Equation~\eqref{eq:higher} gives the higher homotopy groups.
The decomposition in \cite[Corollary~1.2]{HuClosures},
together with CW homotopy type, gives \eqref{eq:stablerationaltype}.

Stable rationality gives $\operatorname{CH}_0(X)=\mathbb{Z}$
by weak factorization \cite[Theorem~0.1.1]{AKMW} and the formulas for zero-cycles
\cite[Proposition~6.7 and Theorem~3.3]{Fulton}.
For $n\geq4$, Suzuki's torsion theorem \cite[Theorem~1.1]{SuzukiSmall} and Corollary~\ref{cor:uniquelydivisible}
show that $D_1(X)$ is uniquely divisible. In dimensions two and three,
combine \cite[Corollary~6.3]{HuClosures} with Corollary~\ref{cor:uniquelydivisible}.
The vanishing of both Abel--Jacobi kernel quotients also follows from Theorem~\ref{thm:AJstablebirational}.
Finally, \eqref{eq:stablerationalcomparison} in degree two
and Propositions~\ref{prop:fullhausdorff} and~\ref{prop:chowtopology} give \eqref{eq:stablerationalchow}.
\end{proof}
For $n=3$ Corollary~\ref{cor:codimtwostable} gives $D_1(X)=0$.
In dimension four Example~\ref{ex:smoothrationalblowup} has $D_1(X)\neq0$.
For a more general integral comparison theorem for smooth projective
varieties separably rationally connected in codimension one, see  \cite[Theorem~1.1]{HuWu}.

\subsection{Descent to singular rational varieties}

The following descent result uses only the topology of the quotient
and proper pushforward. It applies also to singular varieties.

\begin{proposition}\label{prop:compactdescent}
Let $f:Y\longrightarrow X$ be a surjective morphism of connected projective varieties
and let $0\leq p<\dim X$.
Then $f_{Q,p}:Q_p(Y)\longrightarrow Q_p(X)$ is an open surjection and
$f_{\Lambda,p}$ has torsion cokernel. In particular $s_p(X)\leq s_p(Y)$.
\end{proposition}
\begin{proof}
Write $Q_p(Y)$ as an increasing union of finite coordinate tori $C_j$,
and set $B_j=f_{Q,p}(C_j)$. These subgroups are compact and closed.
For every component $c$ of $\mathcal{Z}_p(Y)$ whose pushforward lies
in $G_p(X)$, choose $y_c$ in that component and set $b_c=q_p(f_*y_c)$.
There are only countably many components by the finite number of
components of each Chow variety.

Fix a finite coordinate torus $A$ in $Q_p(X)$. For any $a=q_p(z)\in A$
there are $N\geq1$ and $y\in\mathcal{Z}_p(Y)$ with $Nz=f_*y$.
Indeed, above the generic point of each irreducible component of $z$
one can take a closed point of its fiber, close it up and clear the degrees.
The cycle $y-y_c$ belongs to $G_p(Y)$ for the component $c$ of $y$.
We obtain a countable closed cover
\[
 A=\bigcup_{N,c,j}\{a\in A:Na\in b_c+B_j\}.
\]
Each nonempty member is a coset of a closed subgroup of $A$.
By the Baire category theorem one has nonempty interior. Its subgroup
is open, hence equals $A$ by connectedness. Subtracting two points and
using $NA=A$ gives $A\subset B_j$.

In particular $f_{Q,p}$ is surjective. 
The restricted surjection
$C_j\cap f_{Q,p}^{-1}(A)\longrightarrow A$ is a quotient map by compactness.
Testing openness on every $A$ proves that $f_{Q,p}$ is a quotient map,
hence open. 
The surjection of finite-dimensional tori $C_j\longrightarrow B_j$
has image of finite index on fundamental groups. Since every loop in
$Q_p(X)$ lies in such an $A$, a nonzero multiple of its class is in the
image of $f_{\Lambda,p}$. Tensoring with $\mathbb{Q}$ gives the rank inequality.
\end{proof}

The degree bound in Proposition~\ref{prop:descent} can fail for a singular target.

\begin{example}
Let $\nu:E\longrightarrow C$ be the normalization of the projective curve
obtained by identifying the origin of an elliptic curve $E$ with a point
$a\neq0$ \cite[Tags 0E35 and 0C1H]{Stacks}. Then
\[
 A_0(C)\cong E/\langle a\rangle,\quad
 Q_0(C)\cong E/\overline{\langle a\rangle}.
\]
Indeed, principal divisors on $C$ are the pushforwards of principal
divisors on $E$ \cite[Section~1.4]{Fulton}, and on zero-cycles the only
additional relation is $[a]-[0]$. This proves the first identification.
For the second, the continuous surjection $E=Q_0(E)\longrightarrow Q_0(C)$
kills $\overline{\langle a\rangle}$. Conversely the map
$E\longrightarrow E/\overline{\langle a\rangle}$ descends continuously to
$C$ since $\nu$ is a quotient map. Addition on symmetric powers extends it
to a continuous homomorphism on degree zero cycles which kills $R_0(C)$,
hence also its closure. This gives the inverse of $E/\overline{\langle a\rangle}\longrightarrow Q_0(C)$.

If $a$ has exact order $N>1$, the induced homomorphism of lattices has
cokernel $\mathbb{Z}/N\mathbb{Z}$ although $\deg\nu=1$. If
$a=(\alpha,0)$ in real torus coordinates $E\cong\mathbb{T}^2$ with
$\alpha$ the class of an irrational number, then $s_0(C)=1$.
\end{example}

\begin{corollary}\label{cor:rationalfinite}
If $X$ is an integral rational projective variety of dimension at least two,
then $\Lambda_1(X)$ is finitely generated.
For a smooth projective resolution $\widetilde{X}\longrightarrow X$,
\begin{equation}\label{eq:rationalrankbound}
 \operatorname{rank}\Lambda_1(X)\leq\operatorname{rank}\Lambda_1(\widetilde{X})
 = b_3(\widetilde{X}).
\end{equation}
\end{corollary}
\begin{proof}
The resolution is smooth, projective, and rational.
Theorem~\ref{thm:stablyrationalclosure} gives $\operatorname{rank}\Lambda_1(\widetilde{X})=b_3(\widetilde{X})$.
Proposition~\ref{prop:compactdescent} proves \eqref{eq:rationalrankbound}.
Finite generation follows because the lattice is free \cite[Theorem~1.1]{HuClosures}.
\end{proof}
For example, if $C\subset\mathbb{P}^3$ is a smooth connected curve of genus $g$,
then $\Lambda_1(\operatorname{Bl}_C\mathbb{P}^3)\cong\mathbb{Z}^{2g}$
by \cite[Proposition~7.14]{HuClosures}.
The same finiteness statement holds for unirational projective varieties
by resolving a dominant rational map from a projective space.
If the target is smooth, one may apply Proposition~\ref{prop:descent}
to the composite from the resolution of the source and then push the
transfer forward to the source. This gives a uniform exponent for the lattice cokernel.

\subsection{A restriction obstruction for zero-cycles}

We first record a restriction criterion for zero-cycles on a divisor in a threefold.

\begin{proposition}\label{prop:restrictioncoker}
Let $Y$ be a smooth projective threefold and $i:S\hookrightarrow Y$ a smooth connected divisor.
Let $i_*$ denote the cohomological Gysin map and $i^*$ the Chow restriction.
If
\[
 \ker\bigl(i_*:H^{2,0}(S)\longrightarrow H^{3,1}(Y)\bigr)\neq0,
\]
then
\begin{equation*}
 \dim_{\mathbb{Q}}
 \frac{\operatorname{CH}_0(S)_{\mathbb{Q}}}{i^*\operatorname{CH}_1(Y)_{\mathbb{Q}}}
 =\mathfrak{c}.
\end{equation*}
In particular, this holds when $Y\subset\mathbb{P}^4$ is a smooth hypersurface of degree $d\geq4$
and $S$ is a smooth hyperplane section.
\end{proposition}
\begin{proof}
Choose $0\neq\omega\in H^{2,0}(S)$ with $i_*\omega=0$.
We use the generic point form of decomposition of the diagonal
\cite[Lemmas~1--3]{Laterveer}. Suppose the quotient
has a basis of cardinality less than $\mathfrak{c}$. Choose representatives
on $S$ and an algebraically closed subfield $k\subset\mathbb{C}$ of
cardinality less than $\mathfrak{c}$ over which $Y,S,i$ and all these
representatives are defined. This is possible since each uses only
finitely many coefficients. Write $Y_k,S_k$ for the models.
Embed $K=k(S_k)$ in $\mathbb{C}$ over $k$, and let $\eta$ denote the
resulting generic point of $S_k$.

By the basis assumption there is a zero-cycle $c$ with rational coefficients defined over
$k$ such that $[\eta]_{\mathbb{C}}-c_{\mathbb{C}}$ lies in the image of
$i^*$ with rational coefficients. We claim that
\[
 [\eta]-c_K=i_K^*\gamma
 \quad\text{in }\operatorname{CH}_0((S_k)_K)_{\mathbb{Q}},
 \quad \gamma\in\operatorname{CH}_1((Y_k)_K)_{\mathbb{Q}}.
\]
Indeed, the preimage and the rational equivalence involve finitely
many coefficients. Spread them out over a smooth integral scheme $W$ of
finite type over $K$. After shrinking $W$, the resulting equality holds
in the rational Chow group of $(S_k)_K\times_K W$. Refined Gysin pullback
at a closed point of $W$ commutes with the pullback along $i$ and gives
the desired equality over a finite extension of $K$. The refined Gysin
map also commutes with proper pushforward \cite[Theorems~6.2 and~6.4]{Fulton}.
Taking the trace and dividing by the degree
therefore gives the claim.

Spread $\gamma$ over $S_k$ and take its closure. By localization, after
base change to $\mathbb{C}$ we obtain
\[
 [\Delta_S]=(\operatorname{id}_S\times i)^*\Xi+[S]\times c_{\mathbb{C}}+Z
 \quad\text{in }\operatorname{CH}^2(S\times S)_{\mathbb{Q}},
\]
where $\Xi\in\operatorname{CH}^2(S\times Y)_{\mathbb{Q}}$ and $Z$ is
supported on $D\times S$ for a proper closed subset $D\subset S$.
Act from the second factor to the first on $H^{2,0}(S)$.
The first term sends $\omega$ to $\Xi^*(i_*\omega)=0$ by the projection
formula. The constant term acts trivially. The last term has image
supported on $D$ in $H^2(S,\mathbb{C})$, hence of type $(1,1)$, since
degree-two cohomology with such support maps into the span of divisor
classes. Thus it too annihilates $\omega$, contradicting the diagonal
action. The opposite cardinal bound follows by counting cycles.

For a hypersurface, adjunction gives
$h^{2,0}(S)=\binom{d-1}{3}>0$ and weak Lefschetz with Poincar\'e duality
gives $H^{3,1}(Y)=0$.
\end{proof}

\subsection{Normal rational fourfolds}
Consider the compactification of \cite[Section~3.2]{HuIG} in degree $d\geq4$.
Let $f(x_0,\ldots,x_4)$ be a homogeneous polynomial of degree $d$ such that
\[
 Y=(f=0)\subset\mathbb{P}^4,\quad S=Y\cap(x_0=0)
\]
are smooth. Set
\begin{equation*}
 X_f=\bigl(x_5f(x_0,\ldots,x_4)-x_0^{d+1}=0\bigr)\subset\mathbb{P}^5.
\end{equation*}
Its open set $U=X_f\cap(x_0\neq0)$ is isomorphic to $\mathbb{A}^4\setminus(f(1,x_1,\ldots,x_4)=0)$,
so $X_f$ is rational.
Its boundary is
\[
 X_f\setminus U=B_0\cup C(S),\quad
 B_0=(x_0=x_5=0)\cong\mathbb{P}^3,
\]
where $C(S)$ is the projective cone over $S$ with vertex $v=[0:\cdots:0:1]$.

Write $h_Y,h_S$ for the hyperplane classes of $Y,S$ and $i:S\hookrightarrow Y$
for the inclusion. For $s\in S$, let $\ell_s$ be the line joining $s$ to $v$.
We first compute the Chow group of the chart $T=X_f\setminus B_0$.

\begin{lemma}\label{lem:affinechartchow}
The map sending a point of $S$ to the restriction of its ruling line
induces an isomorphism
\[
 \operatorname{CH}_0(S)/\operatorname{im}\theta
 \xrightarrow{\ \sim\ }\operatorname{CH}_1(T),\quad
 \theta:\operatorname{CH}_1(Y)\longrightarrow\operatorname{CH}_0(S),\quad
 \theta(\gamma)=(\deg\gamma)h_S^2-(d+1)i^*\gamma.
\]
\end{lemma}
\begin{proof}
Since $x_5=0$ on $X_f$ implies $x_0=0$,
the open set $T$ is the affine hypersurface
\[
 T=\bigl(f(x_0,\ldots,x_4)=x_0^{d+1}\bigr)\subset\mathbb{A}^5.
\]
Its only singular point is the origin. Indeed,
Euler's identity applied to the vanishing of the partial derivatives forces $x_0=0$,
after which smoothness of the projective hypersurface $Y$ excludes every nonzero singular point.

Let $\sigma:Z\longrightarrow T$ be the blow-up at the origin.
The projection $\pi:Z\longrightarrow\mathbb{P}^4$
identifies $Z$ with the hypersurface in the total space of $\mathcal{O}_{\mathbb{P}^4}(-1)$ locally given by
\begin{equation}\label{eq:blowupchart}
 f(u)=t u_0^{d+1},
\end{equation}
where $u$ is a projective direction and $t$ is the radial coordinate.
This follows by substituting $x=tu$
and removing the common factor $t^d$.
Over $u_0\neq0$ the coordinate $t$ is uniquely determined,
so this open subset of $Z$ is $\mathbb{A}^4$.
Its complement is
\[
 j:D=\operatorname{Tot}(\mathcal{O}_S(-1))\hookrightarrow Z,
 \quad \varpi:D\longrightarrow S.
\]
Smoothness of $S$ shows directly from \eqref{eq:blowupchart}
that $Z$ is smooth along $D$. Elsewhere $\partial(f-tu_0^{d+1})/\partial t\neq0$.
The exceptional divisor of $\sigma$ is the zero section $\iota:Y\hookrightarrow Z$.

Write $\operatorname{CH}^{a}(V,b)$ for Bloch's higher Chow group of
codimension $a$ and degree $b$. Localization \cite{BlochMoving} gives
\[
 \operatorname{CH}^3(\mathbb{A}^4,1)\longrightarrow
 \operatorname{CH}_1(D)\xrightarrow{j_*}\operatorname{CH}_1(Z)
 \longrightarrow\operatorname{CH}^3(\mathbb{A}^4)\longrightarrow0.
\]
Both outer groups vanish by homotopy invariance
\cite[Theorem~2.1]{BlochHigher}. They reduce to the corresponding groups of a point,
and there are no codimension three cycles on the algebraic one-simplex.
Thus,  $j_*\varpi^*:\operatorname{CH}_0(S)\longrightarrow\operatorname{CH}_1(Z)$
is an isomorphism. The fiber over $s\in S$ maps isomorphically to
$\ell_s\cap T$ under $\sigma$.
Since $\sigma$ is an isomorphism off its exceptional divisor
and a point has no one-cycles, ordinary localization also gives
\begin{equation}\label{eq:affinechartlocalization}
 \operatorname{CH}_1(Y)\xrightarrow{\iota_*}\operatorname{CH}_1(Z)
 \longrightarrow\operatorname{CH}_1(T)\longrightarrow0.
\end{equation}

Write $h=c_1(\mathcal{O}_{\mathbb{P}^4}(1))$.
Under the isomorphism $j_*\varpi^*$,
the first map in \eqref{eq:affinechartlocalization} is
\begin{equation}\label{eq:exceptionalchowmap}
 \gamma\longmapsto (\deg\gamma)h_S^2-(d+1)i^*\gamma.
\end{equation}
To check the coefficient without a smoothness assumption on the curves representing $\gamma$,
use the moving lemma on $Y$ to make them meet $S$ properly.
Factor $\pi$ as
\[
 Z\xrightarrow{\ k\ }M=\operatorname{Tot}(\mathcal{O}_{\mathbb{P}^4}(-1))
 \xrightarrow{\ q\ }\mathbb{P}^4,
\]
where $q$ is flat and $k$ is a Cartier embedding.
The pullback $\pi^*$ is $k^!q^*$. For an integral curve $C\subset Y$ not contained in $S$,
the scheme $q^{-1}(C)$ is the total space of a line bundle on $C$.
On it, the equation cutting out $Z$ restricts to $-t u_0^{d+1}$.
Cartier divisor additivity shows that its intersection cycle is the zero section $C$
with multiplicity one, together with $d+1$ times the fibers over the Cartier intersection $C\cdot S$.
The Cartier intersection records the local lengths even when $C$ is singular.
Extending additively and using the refined pullback gives
\[
 \pi^*([\gamma]_{\mathbb{P}^4})
 =\iota_*\gamma+(d+1)j_*\varpi^*(i^*\gamma).
\]

Since $[\gamma]_{\mathbb{P}^4}=(\deg\gamma)h^3$ and the divisor $D$ represents $\pi^*h$,
the projection formula gives $\pi^*h^3=j_*\varpi^*(h_S^2)$.
This proves \eqref{eq:exceptionalchowmap}.
The moving and intersection formulas used are those of \cite[Chapters~6 and~8]{Fulton}.
Consequently \eqref{eq:affinechartlocalization} gives the stated integral presentation.
\end{proof}

Let $B^0=\ker(\deg:\operatorname{CH}_1(Y)\longrightarrow\mathbb{Z})$
and $m=m(Y)$, so $\deg\operatorname{CH}_1(Y)=m\mathbb{Z}$. The class
$h_Y^2$ has degree $d$, hence $m$ divides $d$.

\begin{theorem}\label{thm:fourfold}
The variety $X_f$ is a normal rational projective fourfold. We have \begin{gather*}
 \operatorname{CH}^{\mathrm{Haus}}_1(X_f)
    \cong\mathbb{Z}\oplus\mathbb{Z}/m\mathbb{Z}\quad\text{with the discrete topology},\\
 D_1(X_f)=A_1(X_f)\cong
 \operatorname{CH}_0(S)^0\big/\bigl((d+1)i^*B^0\bigr),\\
 \dim_{\mathbb{Q}}D_1(X_f)_{\mathbb{Q}}=\mathfrak{c}.
 \end{gather*}
In particular $Q_1(X_f)=0$ and
$R_1(X_f)\subsetneq\operatorname{CR}_1(X_f)=G_1(X_f)$.
The torsion subgroup of the Hausdorff group is isomorphic to
$H^4(Y,\mathbb{Z})/\operatorname{cl}(\operatorname{CH}^2(Y))$.
\end{theorem}
\begin{proof}
The equation is primitive and linear in $x_5$, hence irreducible.
Its reduced singular locus is $S\cup\{v\}$ by the Jacobian criterion. Normality
follows from Serre's criterion, and the chart $U$ gives rationality.

Localization at $B_0$ shows that the kernel of restriction to $T$ is
generated by a line in $B_0$. This line has degree one, so
\[
 (\deg,\operatorname{res}_T):
 \operatorname{CH}_1(X_f)\xrightarrow{\ \sim\ }
 \mathbb{Z}\oplus\operatorname{CH}_1(T).
\]
Since $\deg h_S^2=d$ and $\deg i^*\gamma=\deg\gamma$, we have
$\deg\theta(\gamma)=-\deg\gamma$. Lemma~\ref{lem:affinechartchow}
therefore gives the exact sequence
\[
 0\longrightarrow\frac{\operatorname{CH}_0(S)^0}{(d+1)i^*B^0}
 \longrightarrow\operatorname{CH}_1(T)
 \xrightarrow{\ \deg_S\bmod m\ }\mathbb{Z}/m\mathbb{Z}
 \longrightarrow0,
\]
where $\deg_S$ is computed on a lift to $S$.
Under the preceding decomposition the left term, placed in degree zero
on $X_f$, is represented by differences of ruling lines.
The family of these lines is flat over $S$ and induces a continuous
homomorphism on cycles preserving rational equivalence. Indeed it is
flat pullback to the incidence $\mathbb{P}^1$-bundle followed by proper
pushforward. Since $\operatorname{Alb}(S)=0$ by weak Lefschetz,
\eqref{eq:zero-closure} shows that all these differences map to $D_1(X_f)$.
Conversely $A_1(X_f)$ is divisible \cite[(2.2)]{HuClosures}, so its
image in $\mathbb{Z}\oplus\mathbb{Z}/m\mathbb{Z}$ is zero.
This identifies the left term with $D_1(X_f)=A_1(X_f)$.
Discreteness follows from openness of $G_1(X_f)$.

After tensoring with $\mathbb{Q}$, the map
$\operatorname{CH}_0(S)^0\longrightarrow
\operatorname{CH}_0(S)/i^*\operatorname{CH}_1(Y)$ is surjective
because the image of $i^*$ contains a cycle of nonzero degree.
Its kernel after rationalization is $(i^*B^0)_{\mathbb{Q}}$.
Proposition~\ref{prop:restrictioncoker} gives the asserted dimension.
Finally, integral weak Lefschetz and Poincar\'e duality identify
$H^4(Y,\mathbb{Z})$ with $\mathbb{Z}$ by pairing with $h_Y$.
All of it has type $(2,2)$, and the image of the cycle map is
$m\mathbb{Z}$ in this identification.
\end{proof}

\begin{corollary}
For a set of degrees $d$ of positive density and very general $Y$ of
each such degree, the torsion subgroup of
$\operatorname{CH}^{\mathrm{Haus}}_1(X_f)$ is cyclic of order $d$.
It is nonzero for very general $Y$ in a set of degrees of density one.
\end{corollary}
\begin{proof}
Apply \cite[Theorem~3, Corollary~4 and Theorem~5]{Paulsen} to
the integral Hodge defect in Theorem~\ref{thm:fourfold}.
\end{proof}

For a very general quintic $Y$, \cite[Theorem~1.1 and Section~3.2]{HuIG}
gives infinite rational rank for $L_1H_3(X_f)$. Since $Q_1(X_f)=0$,
\eqref{eq:exact} identifies this group with $\pi_1\operatorname{CR}_1(X_f)$.

\begin{corollary}
For every $m\geq1$ there is a singular rational projective variety $X$ of dimension $m+3$
for which $\pi_m\operatorname{CR}_1(X)$ is not finitely generated,
whereas $\Lambda_1(X)$ is finitely generated.
For $m=1$ the example above has infinite rational rank and zero quotient lattice.
\end{corollary}
\begin{proof}
For $m\geq2$, use \cite[Section~3.2, Proposition~3.2 and Remark~3.4]{HuIG}
with Lawson degree $k=m+2$ and apply \eqref{eq:higher}.
Corollary~\ref{cor:rationalfinite} gives finite generation of the quotient lattice.
The case $m=1$ was proved above.
\end{proof}

\section{Examples and further questions}

\subsection{Divisors and a K3 surface}
For a smooth projective variety, \eqref{eq:classical}
gives $Q^1(X)=\operatorname{Pic}^0(X)$ and $D^1(X)=0$.
Hence Theorem~\ref{thm:squarezero} kills products of algebraically trivial divisor classes
in $\operatorname{CH}^2_{\mathrm{Haus}}(X)$.
In particular, for $X=E\times\mathbb{P}^1$ with $E$ elliptic,
$Q^1(X)=E$ whereas $\mathscr{E}^1(X)=0$.
Here those products already vanish in the ordinary Chow ring, since both classes are pulled back from $E$.

\begin{example}
Let $C$ and $B$ be smooth projective curves of positive genus,
fix $c_0\in C$, $b_0\in B$, and set $S=C\times B$. For $(c,b)\in S$,
let
\[
 a_c=\operatorname{pr}_C^*([c]-[c_0]),\quad
 v_b=\operatorname{pr}_B^*([b]-[b_0])\quad\text{in }A^1(S).
\]
Their product $a_cv_b$ is
\[
 z_{c,b}=[(c,b)]-[(c,b_0)]-[(c_0,b)]+[(c_0,b_0)].
\]
Theorem~\ref{thm:squarezero} gives $z_{c,b}\in D^2(S)$ for every pair.
For a very general pair, however, $z_{c,b}$ is nontorsion in the ordinary Chow group.

Indeed, choose nonzero holomorphic one-forms $\omega_C,\omega_B$.
The family $z_{c,b}$ induces
$\operatorname{pr}_C^*\omega_C\wedge\operatorname{pr}_B^*\omega_B$
on $S$, since only the diagonal term contributes. Mumford's theorem
and countability argument \cite[Section~2]{Mumford} imply that for
each $N\geq1$ the locus $Nz_{c,b}=0$ is contained in a countable union
of proper closed subsets. Take the union over all $N$.
\end{example}

\begin{example}\label{ex:K3sep}
Let $S\subset\mathbb{P}^3$ be a smooth quartic K3 surface. Then
\[
 Q^1(S)=Q^2(S)=0,\quad D^2(S)=\operatorname{CH}_0(S)^0,
 \quad\operatorname{CH}^*_{\mathrm{Haus}}(S)
 \cong\mathbb{Z}\oplus\operatorname{NS}(S)\oplus\mathbb{Z}
\]
as graded groups, with the discrete topology.
The product of divisors is their integral intersection form in the last summand.
Indeed, the divisor cycle map identifies $\operatorname{CH}^1(S)$
with its N\'eron--Severi group $\operatorname{NS}(S)$,
and \eqref{eq:zero-closure} with $\operatorname{Alb}(S)=0$
identifies the zero-cycle Hausdorff quotient with degree.
Proposition~\ref{prop:restrictioncoker} applied to $S\subset\mathbb{P}^3$
gives $\dim_{\mathbb{Q}}D^2(S)_{\mathbb{Q}}=\mathfrak{c}$,
since a line restricts to a class of degree four and generates the image of restriction.
It is uniquely divisible by Roitman's theorem \cite{Roitman}
and divisibility of algebraically trivial zero-cycle classes.
For the nonclosedness and the analogous calculation on $S\times\mathbb{P}^1$,
see \cite[Example~7.1, Theorem~7.3 and Corollary~7.4]{HuClosures}.
\end{example}

\subsection{A smooth rational fourfold}
\begin{example}\label{ex:smoothrationalblowup}
Let $S\subset\mathbb{P}^3\subset\mathbb{P}^4$ be a smooth quartic K3 surface
and set $B=\operatorname{Bl}_S\mathbb{P}^4$.
Then $B$ is a smooth rational projective fourfold and
\begin{equation}\label{eq:smoothrationalchow}
 Q_1(B)=\Lambda_1(B)=0,\quad
 D_1(B)=A_1(B)\cong\operatorname{CH}_0(S)^0,
 \quad\dim_{\mathbb{Q}}D_1(B)=\mathfrak{c}.
\end{equation}
Here $D_1(B)$ is uniquely divisible.
In particular, $R_1(B)$ is a proper dense subgroup of $G_1(B)$. Nevertheless,
\begin{equation*}
 \operatorname{CR}_1(B)\simeq
 K(\mathbb{Z}^{23},2)\times K(\mathbb{Z}^{2},4)\times K(\mathbb{Z},6),
\end{equation*}
so every homotopy group of the closure is finitely generated.
Also $\operatorname{CH}^{\mathrm{Haus}}_1(B)\cong\mathbb{Z}^2$ with the discrete topology.
\end{example}
\begin{proof}
The blow-up formula of Chow groups \cite[Proposition~6.7]{Fulton} identifies $A_1(B)$
with $\operatorname{CH}_0(S)^0$.
Since $\operatorname{Alb}(S)=0$, Corollary~\ref{cor:onecycleblowup} gives
\[
 Q_1(B)=0,\quad D_1(B)=D_0(S)=\operatorname{CH}_0(S)^0.
\]
Example~\ref{ex:K3sep} gives unique divisibility and the stated dimension.
The integral homology formula
\[
 H_k(B,\mathbb{Z})\cong H_k(\mathbb{P}^4,\mathbb{Z})\oplus H_{k-2}(S,\mathbb{Z})
\]
and the K3 Betti numbers give the three ranks $23,2,1$ in closure homotopy degrees $2,4,6$
by Theorem~\ref{thm:stablyrationalclosure}.
All other positive degree groups vanish.
The same theorem, with $H_2(B,\mathbb{Z})=\mathbb{Z}^2$, gives the Hausdorff Chow group.
\end{proof}
Corollary~\ref{cor:codimtwostable} gives $D^2(B)=0$,
whereas \eqref{eq:smoothrationalchow} gives $D^3(B)=D_1(B)\neq0$.
Thus, rational equivalence is closed in codimension two and nonclosed in codimension three
on the same smooth rational fourfold.
The example also has $\mathscr{E}_1(B)=\widetilde{\mathscr{E}}_1(B)=0$.
Therefore, the Chow classes lost under Hausdorffization
can be large even when neither Abel--Jacobi kernel quotient has a remaining component.

\subsection{Discrete Griffiths components}
\begin{example}
Let $V\subset\mathbb{P}^7$ be a smooth six-dimensional quadric,
and let $Z=L_+-L_-$ be the difference of maximal linear $\mathbb{P}^3$'s in its two rulings.
For hypersurfaces $H_1,H_2$ of sufficiently large degrees,
take a very general smooth fourfold
\[
 X=V\cap H_1\cap H_2,\quad z=Z|_X\in\operatorname{CH}^3(X).
\]
By \cite[Theorem~1 and the subsequent example, pp.~349--350]{Nori},
the image of $z$ modulo algebraic equivalence has infinite order.

The integral cycle class of $z$ vanishes.
Weak Lefschetz and Poincar\'e duality identify $H^6(X,\mathbb{Z})$
with $\mathbb{Z}$ by pairing with the hyperplane class.
The two restricted rulings have equal degree, so $[z]=0$.
The same theorems give $H^5(X,\mathbb{Z})=0$,
hence $J^5(X)=0$ and $\operatorname{AJ}(z)=0$.
Thus the image of $z$ in $\Gamma_1(X)$ has infinite order.
As $J^5(X)=0$, also $F_1(X)=0$. Consequently
$\Delta_1(X)\cong\operatorname{Griff}_1(X)$ by Theorem~\ref{thm:fullkernel}.
\end{example}

For a very general cubic sevenfold in $\mathbb{P}^8$ cut by two very
general hypersurfaces of sufficiently large degrees, the resulting
fivefold $X$ has $J^7(X)=0$ and infinite-dimensional
$\operatorname{Griff}_1(X)_{\mathbb{Q}}$ by
\cite[Theorem~2]{AlbanoCollino}. The same argument gives a component
group $\Delta_1(X)$ of countably infinite rank.

\subsection{The finite isogeny obstruction}

Let $T$ and $E$ be the threefold and the elliptic curve furnished by
Ottem and Suzuki \cite[Corollary~4.2]{OS}. For $X=T\times E$, the isogeny kernel
$F_1(X)$ is nonzero \cite[Proposition~8.5 and Corollary~8.6]{HuClosures}.
By \cite[Lemma~2.4]{OS}, $\operatorname{CH}_0(T)=\mathbb{Z}$,
so $\operatorname{CH}_0(X)$ is supported on $\{t\}\times E$ for
any point $t\in T$. The Walker map is injective on torsion by
\cite[Theorem~1.1]{SuzukiSmall}. Hence \cite[Theorem~6.2]{HuClosures}
gives $K_1^{\mathrm{per}}(X)=0$, and \eqref{eq:walkeridentification}
identifies $\mathscr{E}_1(X)$ with the nonzero finite discrete group $F_1(X)$.

\subsection{Further questions}
Does Walker density hold for every smooth projective variety?
By Proposition~\ref{prop:filtrationcomparison} this asks whether
$D^r(X)_{\mathbb{Q}}$ exhausts the second correspondence filtration
step on algebraically trivial classes. A related question is whether
$s_p(X)=s_{n-p-1}(X)$ without the hypotheses of
Proposition~\ref{prop:conditionalduality}. The elliptic ruled surface
in Section~\ref{sec:walkerdensity} shows that equality of ranks alone
does not ensure an integral Lefschetz isomorphism.

Finally, the topology of the Hausdorff quotient leaves open the comparison
of $R_p(X)$ with $\operatorname{CR}_p(X)$ on homotopy groups. A dense
inclusion alone gives no homotopy lifting property.

\end{document}